\documentclass[a4paper,12pt,reqno]{amsart}
\usepackage{amsfonts}
\usepackage{amsmath,array}
\usepackage{amssymb}
\usepackage{mathrsfs, mathtools}
\usepackage[colorlinks]{hyperref}
 \usepackage{graphicx}
\usepackage{enumerate}
\usepackage[usenames]{color}
\usepackage{comment}

\makeatletter
\newcommand{\setword}[2]{%
  \phantomsection
  #1\def\@currentlabel{\unexpanded{#1}}\label{#2}%
}
\makeatother
\newtheorem{thm}{Theorem}[section]
\newtheorem{cor}[thm]{Corollary}
\newtheorem{lem}[thm]{Lemma}
\newtheorem{prop}[thm]{Proposition}

\newtheorem{remark}[thm]{Remark}
\numberwithin{equation}{section}
\usepackage[english]{babel} 
\usepackage{blindtext}

\theoremstyle{definition}
\newtheorem{definition}[thm]{Definition}

\usepackage{cite}
\begin{document}

\allowdisplaybreaks 

 \title[Hardy-Sobolev critical exponent]{An abstract multiplicity theorem with applications to critical Hardy-Sobolev problems involving nonlinear superposition operators}

  \author[Yergen Aikyn, Sekhar Ghosh, Vishvesh Kumar, and Michael Ruzhansky]{Yergen Aikyn, Sekhar Ghosh, Vishvesh Kumar, and Michael Ruzhansky}

\address[Yergen Aikyn]{Department of Mathematics: Analysis, Logic and Discrete Mathematics, Ghent University, Ghent, Belgium}
\email{aikynyergen@gmail.com}

\address[ Sekhar Ghosh]{Department of Mathematics, National Institute of Technology Calicut, Kozhikode, Kerala, India - 673601}
\email{sekharghosh1234@gmail.com / sekharghosh@nitc.ac.in}
\address[Vishvesh Kumar]{Department of Mathematical Sciences,
		Indian Institute of Technology (BHU),
		Varanasi, Uttar Pradesh, 221005, India.}
\email{vishveshmishra@gmail.com }

\address[Michael Ruzhansky]{Department of Mathematics: Analysis, Logic and Discrete Mathematics, Ghent University, Ghent, Belgium\newline and \newline
School of Mathematical Sciences, Queen Mary University of London, United Kingdom}
\email{michael.ruzhansky@ugent.be}

\date{}

\begin{abstract}
We establish an abstract multiplicity theorem for variational problems with critical Hardy–Sobolev growth by means of the Fadell–Rabinowitz \(\mathbb{Z}_2\)-cohomological index. We apply this theorem to a class of critical Hardy–Sobolev problems involving nonlinear superposition operators of mixed fractional order associated with signed measures. We obtain multiplicity results for both $(p-1)$-homogeneous and superlinear perturbations, including the case of operators with competing signs. In the superlinear case, we obtain arbitrarily many pairs of nontrivial solutions for sufficiently large values of the parameter $\lambda$ under appropriate assumptions on the negative part of the measure. Our results are new even in the case $p=2$.
\end{abstract}
\keywords{Abstract multiplicity theorem, Hardy-Sobolev exponent, Superposition operators, Cohomological index}
\subjclass{35R11, 35A15, 35A01, 35P30, 35J92.}
\maketitle

\section{Introduction and Main Results}\label{sec:introduction}

The study of nonlinear elliptic equations involving Sobolev and Hardy-Sobolev critical growth has played a central role in the nonlinear analysis of PDEs for decades. A fundamental difficulty in studying such problems is the loss of compactness of the embeddings due to the presence of the critical exponent. This issue prevents the direct application of classical variational methods. The pioneering work due to Brezis and Nirenberg \cite{BrezisNirenberg1983} initiated a systematic investigation of critical elliptic equations through the problem
\begin{equation}\label{intro:BN}
\begin{cases}
-\Delta u=\lambda u+|u|^{2^*-2}u & \text{in }\Omega,\\
u=0 & \text{on }\partial\Omega,
\end{cases}
\end{equation}
where $\Omega\subset\mathbb{R}^N$ is a bounded domain with smooth boundary, $N\geq3$, $2^*=2N/(N-2)$ is the critical Sobolev exponent, and $\lambda>0$ is a parameter. Their results revealed the delicate interplay between critical nonlinearities, spectral properties, and the dimension of the underlying domain.

One of the fundamental difficulties in the variational study of elliptic equations involving critical growth nonlinearities arises from the failure of compactness of Sobolev embeddings at the critical exponent. The breakthrough in understanding this phenomenon was achieved by Lions \cite{Lions1985a,Lions1985b}, who developed the concentration--compactness principle in the limiting case and provided a systematic framework for analyzing the concentration phenomena responsible for the loss of compactness. Subsequently, Chabrowski \cite{Chabrowski1995} established a concentration--compactness principle at infinity and investigated its applications to semilinear elliptic equations involving critical and subcritical Sobolev exponents. Moreover, Chabrowski \cite{Chabrowski1995a} studied multiplicity of solutions for a nonhomogeneous $p$-Laplacian problem involving critical Sobolev growth. These contributions have played a significant role in the development of variational methods for nonlinear elliptic equations with critical nonlinearities. In particular, concentration--compactness arguments provide an important mechanism for recovering compactness of Palais--Smale sequences below suitable critical energy levels. In the presence of Hardy--Sobolev nonlinearities, the singular weight introduces additional difficulties in the analysis of concentration phenomena, while the corresponding optimal embedding constants determine the relevant critical energy thresholds. These works have also motivated extensive investigations of critical problems associated with linear, quasilinear, and nonlocal elliptic operators.

An important extension of the classical critical growth problems concerns elliptic equations involving singular weights of Hardy and Hardy-Sobolev type. We recall the following Hardy--Sobolev inequality
\begin{equation}\label{hs-local}
\mathcal{S}_{\alpha,p}\left(\int_{\mathbb{R}^N}\frac{|u|^{p^*(\alpha)}}{|x|^\alpha}\,dx\right)^{p/p^*(\alpha)}
\leq\int_{\mathbb{R}^N}|\nabla u|^p\,dx,
\end{equation}
where $1<p<N$, $0\leq\alpha<p$, and \(p^*(\alpha)=\frac{p(N-\alpha)}{N-p}.\) Here $\mathcal{S}_{\alpha,p}>0$ denotes the optimal Hardy--Sobolev constant. Observe that the exponent $p^*(\alpha)$ interpolates between the classical Sobolev critical exponent $p^*:=p^*(0)=Np/(N-p)$, corresponding to $\alpha=0$, and the limiting Hardy exponent $p$, as $\alpha$ approaches $p$. The classical Hardy inequality has its origins in the work of G. H. Hardy and can be seen in Hardy, Littlewood, and P\'olya \cite{HLP1934}. For a systematic treatment of
weighted Sobolev spaces, Hardy-type inequalities,
and the associated embedding theorems, we refer
to the monographs of Kufner \cite{Kufner1985}
and Maz'ya \cite{Mazya2011}. The weighted embedding associated with \eqref{hs-local} is continuous but fails to be compact at the critical exponent. In past decades, the study of optimal constants, extremal functions, and related concentration phenomena has received considerable attention. For instance, Catrina and Wang \cite{CatrinaWang2001} studied sharp constants, existence, and radial symmetry of extremal functions across the entire Caffarelli--Kohn--Nirenberg inequality family. This framework encompasses the Hardy inequality as a limiting case in which extremals fail to exist, and it contrasts the classical Hardy--Sobolev regime, in which extremals are radial, with weighted regimes in which symmetry breaking occurs. Secchi, Smets, and Willem \cite{SecchiSmetsWillem2003} established the sharp constant for a generalized Hardy--Sobolev inequality. Additionally, they employed a dual-symmetrization method to provide an elementary proof regarding the radial symmetry of optimal minimizers (see also \cite{LinWang2004}). In the semilinear setting, Ghoussoub and Kang \cite{GhoussoubKang2004} investigated Hardy--Sobolev critical equations involving boundary singularities, while Ghoussoub and Robert \cite{GhoussoubRobert2006} obtained concentration estimates for critical elliptic equations with singularities on the boundary. We also mention that Garc\'{i}a Azorero and Peral \cite{GarciaPeral1998} established existence and multiplicity results for problems driven by the $p$-Laplacian with a Hardy potential, whereas Ghoussoub and Yuan \cite{GhoussoubYuan2000} investigated the multiplicity of solutions for $p$-Laplacian involving the Hardy--Sobolev critical exponent.

A prototype of such problems for the $p$-Laplacian involving the Hardy--Sobolev critical exponent is given by
\begin{equation}\label{p-hs}
\begin{cases}
-\Delta_pu=\lambda|u|^{p-2}u+\dfrac{|u|^{p^*(\alpha)-2}u}{|x|^\alpha} & \text{in }\Omega,\\
u=0 & \text{on }\partial\Omega.
\end{cases}
\end{equation}
The associated energy functional is given by
\[
I_\lambda(u)=\frac{1}{p}\int_\Omega|\nabla u|^p\,dx-\frac{\lambda}{p}\int_\Omega|u|^p\,dx-\frac{1}{p^*(\alpha)}\int_\Omega\frac{|u|^{p^*(\alpha)}}{|x|^\alpha}\,dx.
\]
The failure of compactness of the weighted critical embedding constitutes a major obstacle to obtaining critical points of $I_\lambda$. For further developments on the existence and multiplicity results for quasilinear problems involving critical Sobolev and Hardy exponents, we refer to Assun\c{c}\~ao, Carri\~ao, and Miyagaki \cite{AssuncaoCarriaoMiyagaki1998}, Ghoussoub and Yuan \cite{GhoussoubYuan2000}, Ambrosio and Isernia \cite{AmbrosioIsernia2018}, Kang \cite{Kang2008}, Filippucci, Pucci, and Robert \cite{FilippucciPucciRobert2009}, and Liang and Zhang \cite{LiangZhang2010} and the references cited therein.

A significant development for variational problems involving critical exponents concerns abstract critical point methods based on the $\mathbb{Z}_2$-cohomological index introduced by Fadell and Rabinowitz \cite{FR-1978}. Since the nonlinear $p$-Laplacian does not admit an orthogonal decomposition into linear eigenspaces, linking arguments based on linear spectral theory cannot be applied directly in the quasilinear framework. To overcome this difficulty, nonlinear variational eigenvalues can be constructed using the cohomological index. Using the cohomological index and a related pseudo-index, Perera, Squassina, and Yang
\cite{PereraSquassinaYangTMNA2016} established
bifurcation and multiplicity results for critical
$p$-Laplacian problems. Subsequently, Perera and Zou
\cite{Perera.Zou.2016} extended this approach to
problems involving the critical Hardy--Sobolev
exponent and established existence, multiplicity,
and bifurcation results for problem \eqref{p-hs},
particularly in the range $\lambda\geq\lambda_1$,
where $\lambda_1$ is the first Dirichlet eigenvalue
of the $p$-Laplacian. The approach combines the cohomological index and a related pseudo-index with suitable compactness estimates below the Hardy--Sobolev critical energy level. Moreover, the associated energy functional satisfies the Palais-Smale condition below the threshold for the optimal constant in \eqref{hs-local}, which is given by
\begin{equation}\label{c-level}
c_{\alpha,p}^*=\left(\frac{1}{p}-\frac{1}{p^*(\alpha)}\right)\mathcal{S}_{\alpha,p}^{p^*(\alpha)/(p^*(\alpha)-p)}
=\frac{p-\alpha}{p(N-\alpha)}\mathcal{S}_{\alpha,p}^{(N-\alpha)/(p-\alpha)}.
\end{equation}
Recently, Perera \cite{Perera CPT} developed abstract multiplicity theorems for critical growth problems using the cohomological index that provide explicit parameter conditions guaranteeing arbitrarily many pairs of solutions and extend the applicability of abstract critical point theory to nonlinear elliptic equations.

The nonlocal counterpart of these problems, driven by the fractional $p$-Laplacian, has also stimulated significant developments in variational methods and critical point theory. For $s\in(0,1)$, the fractional $p$-Laplacian is formally defined by
\[
(-\Delta)_p^su(x)
=
2c_{N,s,p}\,\mathrm{P.V.}
\int_{\mathbb{R}^N}
\frac{|u(x)-u(y)|^{p-2}(u(x)-u(y))}
{|x-y|^{N+sp}}\,dy,
\]
where $c_{N,s,p}>0$ is the normalization constant
specified in Section~2. The corresponding normalized Gagliardo seminorm is given by
\[
[u]_{s,p}^p
=
c_{N,s,p}
\iint_{\mathbb{R}^{2N}}
\frac{|u(x)-u(y)|^p}
{|x-y|^{N+sp}}\,dx\,dy.
\]
For a comprehensive account of fractional Sobolev
spaces, their fundamental properties, and the
associated embedding theorems, we refer to
Di Nezza, Palatucci, and Valdinoci \cite{DPV2012}. Observe that when $sp<N$ and $0\leq\alpha<sp$, the fractional Hardy--Sobolev critical exponent is
\(p_{s,\alpha}^*=\frac{p(N-\alpha)}{N-sp}.\) Thus the corresponding fractional Hardy--Sobolev inequality takes the form
\begin{equation}\label{HS-fractional}
\mathcal{S}_{s,\alpha,p}\left(\int_{\mathbb{R}^N}\frac{|u|^{p_{s,\alpha}^*}}{|x|^\alpha}\,dx\right)^{p/p_{s,\alpha}^*}\leq[u]_{s,p}^p~\text{for}~u\in C_c^{\infty}(\mathbb{R}^N),
\end{equation}
where $\mathcal{S}_{s,\alpha,p}$ denotes the best
constant. As in the local case, the weighted
embedding is continuous but generally fails to be
compact at the critical exponent. In the case
$p=2$, Yang \cite{Yang2015} investigated the
attainment of the optimal constant in the
fractional Hardy--Sobolev inequality on
$\mathbb{R}^N$. For general $p$, Marano and Mosconi
\cite{MaranoMosconi2019} studied the asymptotic
behaviour of the corresponding optimizers. Fractional Hardy inequalities have also been extensively investigated in various geometric settings. Dyda \cite{Dyda2004} studied fractional Hardy inequalities involving the distance to the boundary, while Frank and Seiringer \cite{FrankSeiringer2008,FrankSeiringer2010}
established sharp fractional Hardy inequalities in the whole space and in half-spaces by means of nonlinear ground state representations.

There has been substantial progress on the fractional analogue of problem \eqref{p-hs}, which is given by
\begin{equation}\label{sp-hs}
\begin{cases}
(-\Delta)_p^su=\lambda|u|^{p-2}u+\dfrac{|u|^{p_{s,\alpha}^*-2}u}{|x|^\alpha} & \text{in }\Omega,\\
u=0 & \text{in }\mathbb{R}^N\setminus\Omega.
\end{cases}
\end{equation}
Perera, Squassina, and Yang \cite{PereraSquassinaYang2016} investigated critical fractional $p$-Laplacian problems with possibly vanishing potentials, while Mosconi, Perera, Squassina, and Yang \cite{MPSY2016} studied the fractional Brezis--Nirenberg problem. Moreover, Chen, Mosconi, and Squassina \cite{CMS-2018} investigated nonlocal problems with critical Hardy nonlinearities and established existence results using variational and compactness techniques. Subsequently, Ning, Wang, and Zhang \cite{NWZ-2018} established existence, multiplicity, and bifurcation results for fractional $p$-Laplacian equations involving Hardy--Sobolev critical exponents. These studies demonstrate that the nonlinear spectral constructions and critical-level compactness estimates remain effective for nonlocal problems as well. For further developments we refer to \cite{FrankSeiringer2008, MPSY2016, MaranoMosconi2019, AMS2020} and the references therein. The abstract multiplicity theory developed by Perera \cite{Perera CPT} provides a framework for obtaining arbitrarily many pairs of solutions for sufficiently large values of $\lambda$, together with quantitative parameter estimates expressed in terms of nonlinear variational eigenvalues. In this direction,  El Manouni and Perera \cite{Perera.Manouni.2024} established multiplicity results for nonlocal critical elliptic problems. In particular, they proved that the number of solutions becomes arbitrarily large as the perturbation parameter tends to infinity. These developments motivate us to study the analogous multiplicity phenomena for Hardy--Sobolev critical problems involving more general nonlinear diffusion operators, namely the superposition operators of fractional order.

 In this paper, we are concerned with the following nonlinear superposition of fractional operators
\begin{equation}\label{super operator}
\mathcal{L}_{\mu, p} u:=\int_{[0,1]}(-\Delta)_{p}^{s} u d \mu(s), 
\end{equation}
where the Borel measure $\mu$ is defined as 
\begin{equation}\label{measure}
\mu:=\mu^{+}-\mu^{-}
\end{equation}
with $\mu^{+}$and $\mu^{-}$ being two nonnegative finite Borel measures over $[0,1]$. At the endpoints, we adopt the conventions
\[
(-\Delta)_p^0u:=|u|^{p-2}u
\quad\text{and}\quad
(-\Delta)_p^1u:=-\Delta_pu.
\]
Moreover, we assume that there exist $\bar{s} \in(0,1]$ and $\gamma \geq 0$ such that
\begin{align}
    \mu^{+}([\bar{s}, 1])&>0,  \label{measure1}\\
    \mu^{-}([\bar{s}, 1])&=0 \label{measure2} \text{ and }\\
    \mu^{-}([0, \bar{s})) &\leq \gamma \mu^{+}([\bar{s}, 1]).\label{measure3}
\end{align}
Note that assumption \eqref{measure1} ensures that there exists $s_{\sharp} \in[\bar{s}, 1]$ such that 
\begin{equation}\label{measure4}
\mu^{+}\left(\left[s_{\sharp}, 1\right]\right)>0.
\end{equation}

A general variational framework for superpositions of nonlinear fractional operators given in \eqref{super operator} was developed by Dipierro, Perera, Sportelli, and Valdinoci \cite{DPSV25p}. This formulation includes finite sums of fractional $p$-Laplacians, combinations of local and nonlocal $p$-Laplacians, and continuous superpositions of fractional operators. For instance, choosing
\[
\mu=a_1\delta_{s_1}+a_2\delta_{s_2},\qquad 0<s_1<s_2\leq1,
\]
gives
\[
\mathcal{L}_{\mu,p}u=a_1(-\Delta)_p^{s_1}u+a_2(-\Delta)_p^{s_2}u,
\]
where the coefficients $a_1$ and $a_2$ may have different signs under suitable structural assumptions. In particular, the choice $s_2=1$ leads to a mixed local--nonlocal operator, according to the adopted endpoint normalization.

The general framework for the following nonlinear $(s,p)$-superposition operators, for both $s$ and $p$, is also introduced by Dipierro, Proietti Lippi, Sportelli, and Valdinoci \cite{DPLSV2025}, where the authors considered superpositions involving both the fractional order and the nonlinear exponent, which is of the form
\[
\mathcal{A}_{\nu}u=\iint_{[0,1]\times(1,N)}(-\Delta)_q^su\,d\nu(s,q),
\]
where $\nu$ is a suitable signed measure. This framework includes operators with different differentiability orders and different growth exponents, for example $-\Delta_p-\Delta_q, ~ (-\Delta_p)^{s_1}+(-\Delta_q)^{s_2},~-\Delta_p+\Delta_q$, etc. Both classes of operators include operators with the ``wrong sign" (see \cite{BDVV2026, BV2026, PS2024}), that is, combinations containing fractional components with negative coefficients. Their results provide a general setting for studying existence problems associated with nonlinear superpositions through direct minimization and mountain pass methods.

In \cite{DPSV25p}, the authors also considered critical problems involving the nonlinear superposition operator \eqref{super operator} and established multiplicity results extending the corresponding theory beyond individual fractional $p$-Laplacians and finite sums of fractional operators. The possibility of a signed measure is especially significant, since it allows for operators with the ``wrong sign".

Recently, Bhowmick, Ghosh, and Kumar \cite{BGK-Superlinear} investigated superlinear problems involving the nonlinear superposition operator \eqref{super operator}, which is given by
\begin{equation}\label{intro:BGK-superlinear}
\begin{cases}
\mathcal{L}_{\mu,p}u=f(x,u) & \text{in }\Omega,\\
u=0 & \text{in }\mathbb{R}^N\setminus\Omega,
\end{cases}
\end{equation}
under suitable superlinear growth assumptions on $f$. Under different growth conditions on the nonlinearity $f$, the authors established the existence of infinitely many weak solutions through a variational framework based on the Fountain Theorem. Furthermore, the following Brezis-Nirenberg problem for such operators is studied by Aikyn et al. \cite{AGKR}
\begin{equation}\label{sp-crit}
\begin{cases}
\mathcal{L}_{\mu,p}u=\lambda|u|^{p-2}u+|u|^{p_{s_\sharp}^*-2}u & \text{in }\Omega,\\
u=0 & \text{in }\mathbb{R}^N\setminus\Omega,
\end{cases}
\end{equation}
where $p_{s_\sharp}^*=Np/(N-ps_\sharp)$. Moreover, Bhowmick et al. \cite{BGK-Critical} considered problem \eqref{sp-crit} with the term $\lambda|u|^{p-2}u$ replaced by the sublinear term $\lambda|u|^{q-2}u$, $1<q<p$, and combined a suitable truncation argument with genus theory and compactness arguments to establish the existence of infinitely many solutions. The following Dirichlet eigenvalue problems for the spectral and qualitative theory of nonlinear superposition operators have been studied by Aikyn et al. \cite{AGKR1}
\begin{equation}\label{intro:superposition-spectrum}
\begin{cases}
\mathcal{L}_{\mu,p}u=\lambda|u|^{p-2}u & \text{in }\Omega,\\
u=0 & \text{in }\mathbb{R}^N\setminus\Omega.
\end{cases}
\end{equation}
In particular, the authors established the existence of an unbounded sequence of eigenvalues, and showed that the first eigenvalue is principal, simple and isolated, with eigenfunctions of constant sign. Moreover, each eigenfunction is bounded. They also obtained a mountain pass characterization of the second eigenvalue and investigated shape optimization problems, including the Faber--Krahn inequality.

Motivated by these developments, in the present paper our first objective is to investigate the Hardy--Sobolev critical problem
\begin{equation}\label{main pr 1}
    \begin{cases}\mathcal{L}_{\mu, p} u  =\lambda|u|^{p-2} u+\frac{|u|^{p_{s_\sharp,\alpha}^{*}-2} u}{|x|^\alpha} & \text { in } \Omega, \\ u=0 & \text { in } \mathbb{R}^{N} \backslash \Omega,\end{cases}
\end{equation}
where $\Omega$ is a bounded domain containing the origin in $\mathbb{R}^{N}$ with Lipschitz boundary, $p \in(1, N)$, $0 \leq \alpha<p s_\sharp$, $p_{s_\sharp, \alpha}^{*}=(N-\alpha) p /(N-p s_\sharp)$ is the fractional Hardy-Sobolev exponent, and $\lambda>0$ is a parameter.

In what follows, $\{\lambda_k\}_{k\geq 1}$ denotes
the sequence of variational eigenvalues associated
with the eigenvalue problem \eqref{intro:superposition-spectrum} with $\mu$ replaced by $\mu^+$. These eigenvalues are constructed by means of the $\mathbb{Z}_2$-cohomological index, as recalled in Section~3, and satisfy
\[
0<\lambda_1\leq\lambda_2\leq\cdots
\leq\lambda_k\leq\cdots,
\qquad
\lambda_k\to+\infty
\quad\text{as } k\to+\infty.
\]
Our first main result is the following.
\begin{thm}\label{main result 1}
    Let $\Omega\subset\mathbb{R}^N$ be a bounded domain containing the origin and having Lipschitz boundary. Let $\mu=\mu^{+}-\mu^{-}$with $\mu^{+}$and $\mu^{-}$ satisfying \eqref{measure1}, \eqref{measure2}, and \eqref{measure3}. Let $s_{\sharp}$ be the exponent given by \eqref{measure4}.

Assume that
\begin{equation}\label{main res 1 cond}
\lambda_{l}-\frac{\mathcal{S}_\alpha(p)}{V_\alpha(\Omega)^{\left(ps_{\sharp}-\alpha \right) / (N-\alpha)}}<\lambda<\lambda_{l}=\cdots=\lambda_{l+m-1}
\end{equation}
for some $l, m \geq 1$, where $\mathcal{S}_\alpha(p)$ is the best Hardy-Sobolev constant given in \eqref{HS constant} and 
\begin{equation}\label{constantV}
     V_{\alpha}(\Omega)=\int_{\Omega}|x|^{\alpha p/(p_{s_\sharp,\alpha}^{*}-p)}dx=\int_{\Omega}|x|^{\alpha (N-p s_{\sharp})/(p s_\sharp-\alpha)}dx<+\infty.
\end{equation} 

Then, there exists $\gamma_{0}>0$ depending only on $N, \Omega, p, s_{\sharp}, \alpha, \mu, \lambda$ and $l$ such that if $\gamma \in\left[0, \gamma_{0}\right]$, problem \eqref{main pr 1} has $m$ distinct pairs of nontrivial solutions $\pm u_{1}^{\lambda}, \ldots, \pm u_{m}^{\lambda}$.
\end{thm} 

\begin{cor}
    When $\alpha=0$, Theorem \ref{main result 1} recovers the result stated in \cite[Theorem 1.1]{DPSV25p}.
\end{cor}

\begin{cor}
Taking $\mu=\delta_1$ and $s_{\sharp}=1$, Theorem~\ref{main result 1} recovers the existence and multiplicity conclusions of \cite[Theorems~1.6 and~1.7]{Perera.Zou.2016}. Moreover, taking $\mu=\delta_s$ and $s_{\sharp}=s$ for some $s\in(0,1)$, Theorem~\ref{main result 1} recovers, up to the normalization constant $c_{N,s,p}$, the existence and multiplicity conclusions of \cite[Theorem~1.2]{NWZ-2018}.
\end{cor}

We next consider the following problem, motivated by the abstract multiplicity theory developed in \cite{Perera CPT} and its applications to nonlocal critical problems in \cite{Perera.Manouni.2024}:
\begin{equation}\label{main pr 2}
    \begin{cases}\mathcal{L}_{\mu, p} u  =\lambda|u|^{r-2} u+\frac{|u|^{p_{s_\sharp,\alpha}^{*}-2} u}{|x|^\alpha} & \text { in } \Omega, \\ u=0 & \text { in } \mathbb{R}^{N} \backslash \Omega,\end{cases}
\end{equation}
where $\Omega$ is a bounded domain containing the origin in $\mathbb{R}^{N}$ with Lipschitz boundary, $p \in(1, N)$, $0 \leq \alpha<p s_\sharp$, $p<r<p_{s_\sharp,\alpha}^{*}$, $\lambda>0$ is a parameter, and $p_{s_\sharp, \alpha}^{*}=(N-\alpha) p /(N-p s_\sharp)$ is the fractional Hardy-Sobolev exponent.

Our second main result is stated below.
\begin{thm}\label{main result 2}
     Let $\Omega\subset\mathbb{R}^N$ be a bounded domain containing the origin and having Lipschitz boundary. Let $\mu=\mu^{+}-\mu^{-}$with $\mu^{+}$and $\mu^{-}$satisfying \eqref{measure1}, \eqref{measure2}, and \eqref{measure3}. Let $s_{\sharp}$ be the exponent given by \eqref{measure4}.
 Let $p<r<p_{s_\sharp,\alpha}^{*}$, $m\geq 1$, and let
\begin{equation}\label{main thm 2 cond}
\lambda>r|\Omega|^{r / p-1} \sup _{\tau>0}\left[\frac{\lambda_{m}}{p \tau^{r-p}}-\frac{(ps_{\sharp}-\alpha)}{p(N-\alpha) \tau^{r}}\left( \mathcal{S}_\alpha(p)\right)^{(N-\alpha) / (ps_{\sharp}-\alpha)} -\frac{\tau^{p_{s_\sharp, \alpha}^{*}-r}}{p_{s_\sharp,\alpha}^{*}V_\alpha(\Omega)^{(ps_\sharp-\alpha)  /(N-s_\sharp p)}}\right],
\end{equation}
where $\mathcal{S}_\alpha(p)$ is the best Hardy-Sobolev constant given in \eqref{HS constant} and $V_{\alpha}(\Omega)$ is defined as in \eqref{constantV}. Then, there exists $\gamma_{0}>0$ depending only on $N, \Omega, p, s_{\sharp}, \alpha, r, \mu, \lambda$ and $m$ such that if $\gamma \in\left[0, \gamma_{0}\right]$, problem \eqref{main pr 2} has $m$ distinct pairs of nontrivial solutions $\pm u_{1}^{\lambda}, \ldots, \pm u_{m}^{\lambda}$.

In particular, for every sufficiently small $\gamma\geq 0$, the number of distinct pairs of nontrivial solutions of the problem \eqref{main pr 2} tends to infinity as $\lambda\to+\infty$.
\end{thm}

\begin{remark}
Observe that we have
$$
\frac{\lambda_{m}}{p \tau^{r-p}}-\frac{(ps_{\sharp}-\alpha)}{p(N-\alpha) \tau^{r}}\left( \mathcal{S}_\alpha(p)\right)^{(N-\alpha) / (ps_{\sharp}-\alpha)} -\frac{\tau^{p_{s_\sharp, \alpha}^{*}-r}}{p_{s_\sharp,\alpha}^{*}V_\alpha(\Omega)^{(ps_\sharp-\alpha)  /(N-s_\sharp p)}} \rightarrow-\infty \quad \text { as } \tau \rightarrow 0, \infty.
$$
Hence, the supremum in \eqref{main thm 2 cond} is finite. Moreover, since $\lambda_{m} \rightarrow \infty$, this supremum goes to infinity as $m \rightarrow \infty$.
\end{remark}

\begin{remark}
For $\alpha>0$, Theorem \ref{main result 2} seems to be new even for the $p$-Laplacian and the fractional $p$-Laplacian. The corresponding results for the $p$-Laplacian and fractional $p$-Laplacian equations with critical Sobolev exponents were proved in \cite[Theorem 1.1]{Perera CPT} and \cite[Theorem 1.1]{Perera.Manouni.2024}, respectively.
\end{remark}
Observe that, unlike in problem \eqref{main pr 1}, the perturbation has superlinear growth relative to the homogeneity of the underlying operator. Consequently, the construction and estimation of minimax levels require a substantially different variational approach. Theorem \ref{main result 2} establishes an explicit sufficient lower bound on $\lambda$, expressed in terms of the nonlinear variational eigenvalues and the best Hardy--Sobolev constant, which guarantees the existence of at least $m$ distinct pairs of nontrivial solutions to \eqref{main pr 2}. In particular, for every $m\geq1$, the problem admits at least $m$ distinct pairs of nontrivial solutions whenever $\lambda$ is sufficiently large and $\gamma$ is sufficiently small. Thus, the number of solution pairs becomes arbitrarily large as $\lambda\to\infty$. 

The rest of the paper is organized as follows: In Section 2, we present the preliminaries required for the investigation. In Section 3, we prove the abstract multiplicity theorem related to our problems. Section 4 verifies the abstract hypotheses and establishes the energy level below which the functionals satisfy the Palais--Smale condition. Finally, in Section 5 we prove our main results.

\section{Preliminaries and Functional Space Setting}

We begin by introducing, for $s\in[0,1]$,
the following family of seminorms:
\[
[u]_{s,p}:=
\begin{cases}
\displaystyle
\|u\|_{L^p(\mathbb{R}^N)},
& \text{if } s=0,\\[8pt]
\displaystyle
\left(
c_{N,s,p}\iint_{\mathbb{R}^{2N}}
\frac{|u(x)-u(y)|^p}{|x-y|^{N+sp}}
\,dx\,dy
\right)^{1/p},
& \text{if } s\in(0,1),\\[10pt]
\displaystyle
\|\nabla u\|_{L^p(\mathbb{R}^N)},
& \text{if } s=1,
\end{cases}
\]
where $s\in(0,1)$ and
\[
c_{N,s,p}:=
\frac{sp(1-s)2^{2s-2}}
{\pi^{\frac{N-1}{2}}}
\frac{\Gamma\left(\frac{N+ps}{2}\right)}
{\Gamma\left(\frac{p+1}{2}\right)\Gamma(2-s)}.
\]
Observe that the map $s\longmapsto\frac{c_{N,s,p}}{s(1-s)}$ extends to a strictly positive continuous function
on $[0,1]$. Consequently, there exist constants
$c_1,c_2>0$, depending only on $N$ and $p$, such that
\[
c_1s(1-s)\leq c_{N,s,p}\leq c_2s(1-s)
\quad\text{for all }s\in(0,1).
\]
Let $\Omega\subset\mathbb{R}^N$ be a bounded domain with Lipschitz boundary. We use the Sobolev space $X_{p}(\Omega)$, introduced in \cite{DPSV25p}, which consists of all measurable functions $u: \mathbb{R}^{N} \rightarrow \mathbb{R}$ such that $u=0$ in $\mathbb{R}^{N} \backslash \Omega$ and 
\begin{equation}\label{norm on Xp}
   \rho_{p}(u):=\left(\int_{[0,1]}[u]_{s, p}^{p} d \mu^{+}(s)\right)^{1 / p}< +\infty.
\end{equation}
Now, for $s\in[0,1]$, we define
\[
\mathcal B_{s,p}(u,v):=
\begin{cases}
\displaystyle
\int_{\mathbb R^N}|u|^{p-2}uv\,dx,
& s=0,\\[8pt]
\displaystyle
c_{N,s,p}\iint_{\mathbb R^{2N}}
\frac{|u(x)-u(y)|^{p-2}(u(x)-u(y))
(v(x)-v(y))}
{|x-y|^{N+sp}}\,dx\,dy,
& 0<s<1,\\[8pt]
\displaystyle
\int_{\mathbb R^N}
|\nabla u|^{p-2}\nabla u\cdot\nabla v\,dx,
& s=1.
\end{cases}
\]
The expressions corresponding to $s=0$ and $s=1$ are understood whenever the respective endpoint contributions occur in the energy. For $u,v\in X_p(\Omega)$, we set
\begin{equation}\label{dual pairing +}
\langle u,v\rangle_{\pm}
:=
\int_{[0,1]}\mathcal B_{s,p}(u,v)
\,d\mu^{\pm}(s).
\end{equation}
By H\"older's inequality and the estimate in Lemma~2.1 below, these expressions are well-defined.
Moreover,
\[
\mathcal B_{s,p}(u,u)=[u]_{s,p}^{p}
\]
for every $s\in[0,1]$ relevant to the case.

In this setting, we can ``reabsorb" the negative part of the signed measure $\mu$ :
\begin{lem}\label{reabsorb property}\cite[Proposition 4.1]{DPSV25p} 
Let $p \in(1, N)$ and let assumptions \eqref{measure2} and \eqref{measure3} hold.
Then, there exists $c_{0}=c_{0}(N, \Omega, p)>0$ such that, for any $u \in X_{p}(\Omega)$, we have
$$
\int_{[0, \bar{s}]}[u]_{s, p}^{p} d \mu^{-}(s) \leq c_{0} \gamma \int_{[\bar{s}, 1]}[u]_{s, p}^{p} d \mu(s).
$$
\end{lem}

\begin{lem}\label{uniform prop}\cite[Lemma 4.2]{DPSV25p} 
    $X_{p}(\Omega)$ is a uniformly convex space.
\end{lem} 

We have the following result about the continuous and compact embeddings of $X_p(\Omega)$.
\begin{prop}\label{embedding lem}\cite[Theorem 2.5]{AGKR1} 
    Let $\Omega\subset\mathbb{R}^N$ be a bounded domain with Lipschitz boundary. Let $\mu$ satisfy \eqref{measure1}, \eqref{measure2}, and \eqref{measure3}, and $s_{\sharp}$ be as in \eqref{measure4} and $N/s_{\sharp}>p>1 $.
Then, the space $X_{p}(\Omega)$ is continuously embedded in $W^{s_{\sharp},p}(\Omega)$.
In particular, the embedding 
$$X_p(\Omega) \hookrightarrow L^{q}(\Omega)$$ 
is continuous for any $q \in[1,p_{s_{\sharp}}^{*}]$ and compact for any $q \in[1,p_{s_{\sharp}}^{*})$, where $p_{s_{\sharp}}^{*}=\frac{Np}{N-ps_{\sharp}}$.
\end{prop}
We next recall a Brezis--Lieb type splitting result from \cite[Lemma 5.9]{DPSV25p}, with an additional convergence assumption to account for the local
contribution when $\mu^+(\{1\})>0$.
\begin{lem}\label{BL lemma} 
Let $(u_k)$ be a bounded sequence in $X_p(\Omega)$ such that $u_k\to u$ a.e. in $\mathbb{R}^N$. If $\mu^+(\{1\})>0$, assume additionally that 
\begin{equation}\label{eqqq2.3}
    \nabla u_k\to\nabla u
\quad\text{a.e. in }\Omega.
\end{equation}
Then
\begin{equation*}
\int_{[0,1]}[u]_{s, p}^{p} d \mu^{ \pm}(s)=\lim _{k \rightarrow+\infty}\left(\int_{[0,1]}\left[u_{k}\right]_{s, p}^{p} d \mu^{ \pm}(s)-\int_{[0,1]}\left[u_{k}-u\right]_{s, p}^{p} d \mu^{ \pm}(s)\right).
\end{equation*}
\end{lem} 
\begin{proof}
By the reflexivity of $X_p(\Omega)$ and the compact embedding given in Proposition \ref{embedding lem}, we have $u\in X_p(\Omega)$. Moreover, by Lemma \ref{reabsorb property}, the sequence \[
\left(
\int_{[0,1]}[u_k]_{s,p}^p\,d\mu^-(s)
\right)
\]
is bounded.

Arguing as in \cite[Lemma 5.9]{DPSV25p}, restricted to the measure space
$\mathbb{R}^{2N}\times(0,1)$, we obtain
\begin{align*}
\int_{(0,1)}[u_k]_{s,p}^{p}\,d\mu^\pm(s)
={}&
\int_{(0,1)}[u]_{s,p}^{p}\,d\mu^\pm(s)+
\int_{(0,1)}[u_k-u]_{s,p}^{p}\,d\mu^\pm(s)
+o(1).
\end{align*}
For $s=0$, since $(u_k)$ is bounded in $L^p(\Omega)$ and $u_k\to u$ a.e. in $\Omega$, the classical Brezis--Lieb lemma \cite{BL-83} yields
\[
\|u_k\|_{L^p(\Omega)}^p
=
\|u\|_{L^p(\Omega)}^p
+\|u_k-u\|_{L^p(\Omega)}^p
+o(1).
\]
Now, suppose that $\mu^+(\{1\})>0$. By the definition of $\rho_p$ and the positivity of $\mu^+$, we have
\[
\mu^+(\{1\})
\|\nabla u_k\|_{L^p(\Omega)}^p
\leq \rho_p(u_k)^p.
\]
Since $(u_k)$ is bounded in $X_p(\Omega)$, it follows that $(\nabla u_k)$ is bounded in $L^p(\Omega;\mathbb{R}^N)$. Consequently, by the additional assumption \eqref{eqqq2.3} and the vector-valued Brezis--Lieb lemma, we obtain
\[
\int_\Omega|\nabla u_k|^p\,dx
=
\int_\Omega|\nabla u|^p\,dx
+
\int_\Omega|\nabla(u_k-u)|^p\,dx
+o(1).
\]
Combining the above identities and recalling that
$\mu^-(\{1\})=0$, we conclude the proof.
\end{proof}
\begin{prop}\label{HS embedding lem}
    Let $\Omega\subset\mathbb{R}^N$ be a bounded domain with Lipschitz boundary. Let $\mu$ satisfy \eqref{measure1}, \eqref{measure2}, and \eqref{measure3}, and $s_{\sharp}$ be as in \eqref{measure4}. Assume that $p \in(1, N)$ and $0 \leq \alpha<p s_\sharp$.
Then, the embedding 
$$X_p(\Omega) \hookrightarrow L^{q}\left(\Omega,\frac{d x}{|x|^\alpha}\right)$$ 
is continuous for any $q \in[1,p_{s_{\sharp},\alpha}^{*}]$ and compact for any $q \in[1,p_{s_{\sharp},\alpha}^{*})$, where $p_{s_{\sharp},\alpha}^{*}=\frac{p(N-\alpha)}{N-ps_{\sharp}}$.
\end{prop}
\begin{proof}
    Let $s_{\sharp} \in[\bar{s}, 1]$ be as in \eqref{measure4}. If $\alpha=0$, the claim is exactly Proposition \ref{embedding lem}, so we assume $\alpha>0$.
We define $\theta=\frac{\alpha}{ s_\sharp p_{s_{\sharp}, \alpha}^*}=\frac{\alpha(N-ps_\sharp)}{ps_\sharp(N-\alpha)}$, which belongs to $(0,1)$ since $0<\alpha<ps_\sharp$, and observe that
$$\frac{1}{p_{s_{\sharp},\alpha}^*}=\frac{\theta}{p}+\frac{1-\theta}{p_{s_\sharp}^*}.$$
Then, we can apply Hölder's inequality with exponents $\kappa=\frac{p}{\theta p_{s_{\sharp},\alpha}^*}$ and $\kappa^{\prime}=\frac{p_{s_{\sharp}}^*}{(1-\theta) p_{s_{\sharp},\alpha}^*}$, together with the fractional Hardy inequality (see \cite{FrankSeiringer2008}; for $s_\sharp=1$ this is the classical Hardy inequality) and the fractional Sobolev inequality, to obtain
\begin{align*}
    &\left(\int_{\mathbb{R}^N} \frac{|u|^{p_{s_{\sharp},\alpha}^*}}{|x|^\alpha} d x\right)^{\frac{1}{p_{s_{\sharp},\alpha}^*}}=\left(\int_{\mathbb{R}^N}\left(\frac{|u|^{\theta p_{s_{\sharp},\alpha}^*}}{|x|^{\theta p_{s_{\sharp},\alpha}^* s_\sharp}}\right) \cdot\left(|u|^{(1-\theta) p_{s_{\sharp},\alpha}^*}\right) d x\right)^{\frac{1}{p_{s_{\sharp},\alpha}^*}}\\
    &\leq \left(\int_{\mathbb{R}^N}\left[\frac{|u|^{\theta p_{s_{\sharp},\alpha}^*}}{|x|^{\theta p_{s_{\sharp},\alpha}^* s_\sharp}}\right]^{\frac{p}{\theta p_{s_{\sharp},\alpha}^*}} d x\right)^{\frac{\theta }{p}} \left(\int_{\mathbb{R}^N}\left[|u|^{(1-\theta) p_{s_{\sharp},\alpha}^*}\right]^{\frac{p_{s_\sharp}^*}{(1-\theta) p_{s_{\sharp},\alpha}^*}} d x\right)^{\frac{1-\theta}{p_{s_{\sharp}}^*}}\\
    &= \left(\int_{\mathbb{R}^N}\frac{|u|^{p}}{|x|^{p s_\sharp}} d x\right)^{\frac{\theta}{p}} \left(\int_{\mathbb{R}^N}|u|^{p_{s_\sharp}^*} d x\right)^{\frac{1-\theta}{p_{s_\sharp}^*}}\\
     &\leq \left(C_H[u]_{s_\sharp,p}\right)^{\theta} \left(C_{S}[u]_{s_\sharp,p}\right)^{1-\theta}\leq C[u]_{s_\sharp,p}.
\end{align*}
Consequently, for every $u\in X_p(\Omega)$,
we have
\begin{equation}\label{eqq-w}
\left(
\int_\Omega
\frac{|u|^{p_{s_\sharp,\alpha}^{*}}}
{|x|^\alpha}\,dx
\right)^{1/p_{s_\sharp,\alpha}^{*}}
\leq C[u]_{s_\sharp,p}.
\end{equation}
Moreover, by \cite[Theorem~3.2]{DPSV25p},
there exists $C_1>0$, independent
of $s$, such that
\[
[u]_{s_\sharp,p}\leq C_1[u]_{s,p}
\quad\text{for every }s\in[s_\sharp,1].
\]
Combining this with \eqref{eqq-w}, taking $p$-th power on both sides and integrating with respect to $d\mu^+(s)$ over $[s_\sharp,1]$, we obtain
\begin{align}
&\mu^+([s_\sharp,1])
\left(
\int_\Omega
\frac{|u|^{p_{s_\sharp,\alpha}^{*}}}
{|x|^\alpha}\,dx
\right)^{p/p_{s_\sharp,\alpha}^{*}}
\leq C_2
\int_{[s_\sharp,1]}[u]_{s,p}^p\,d\mu^+(s)
\leq C_2\rho_p(u)^p.
\label{eqq-we}
\end{align}
Note that from \eqref{measure4} we have $\mu^+([s_\sharp,1])>0$. Thus, it follows from \eqref{eqq-we} that
\[
\left(
\int_\Omega
\frac{|u|^{p_{s_\sharp,\alpha}^{*}}}
{|x|^\alpha}\,dx
\right)^{1/p_{s_\sharp,\alpha}^{*}}
\leq C_3\rho_p(u).
\]
Therefore, we have the continuous embedding
for the critical exponent. For $1\leq q<p_{s_\sharp,\alpha}^{*}$, it follows from
H\"older's inequality and the fact that $\int_\Omega |x|^{-\alpha}\,dx<+\infty.$

We next establish the compactness of the embedding (see also \cite[Lemma 2.3]{CMS-2018}.) Let $1\leq q<p_{s_\sharp,\alpha}^{*}$ and let $(u_n)$ be a bounded sequence in $X_p(\Omega)$. Since $q<\frac{p(N-\alpha)}{N-ps_\sharp},$ we can choose $t>1$ such that
\[
\alpha t<N
\quad\text{and}\quad
qt'<p_{s_\sharp}^{*},
\]
where $t'=t/(t-1)$. By Proposition~\ref{embedding lem}, up to a subsequence, there exists $u\in X_p(\Omega)$ such that
\[
u_n\to u
\quad\text{strongly in }L^{qt'}(\Omega).
\]
Consequently, by H\"older's inequality,
\begin{align*}
\int_\Omega\frac{|u_n-u|^q}{|x|^\alpha}\,dx
&\leq
\left(\int_\Omega |x|^{-\alpha t}\,dx\right)^{1/t}
\left(\int_\Omega|u_n-u|^{qt'}\,dx\right)^{1/t'}
\\
&\longrightarrow 0.
\end{align*}
This proves the desired compactness. 
\end{proof}
\begin{remark}
    Observe that the exponent $p_{s_\sharp,\alpha}^{*}$
is critical with respect to the fractional order
$s_\sharp$. However, if $\mu^+((s_\sharp,1])>0$,
the corresponding weighted embedding is compact.
Indeed, in this case there exists
$s_0\in(s_\sharp,1]$ such that
$\mu^+([s_0,1])>0$, and the conclusion follows
from Proposition~\ref{HS embedding lem}, since
$p_{s_\sharp,\alpha}^{*}<p_{s_0,\alpha}^{*}$.
\end{remark}

Furthermore, as a consequence of
Proposition~\ref{HS embedding lem}, the best
Hardy--Sobolev constant
\begin{equation}\label{HS constant}
\mathcal{S}_\alpha(p)
:=
\inf_{u\in X_p(\Omega)\setminus\{0\}}
\frac{
\displaystyle\int_{[0,1]}[u]_{s,p}^{p}\,d\mu^+(s)}
{\displaystyle
\left(\int_\Omega
\frac{|u|^{p_{s_\sharp,\alpha}^{*}}}{|x|^\alpha}
\,dx\right)^{p/p_{s_\sharp,\alpha}^{*}}}
\end{equation}
is strictly positive.

\section{Abstract Multiplicity Theorems}

In this section, we introduce a general abstract setting and state some abstract multiplicity theorems that will then be applied to prove our main results. 

As already noted in the introduction, the abstract critical point theorems that we use are based on the cohomological index theory. In the following, we recall the definition of $\mathbb{Z}_{2}$-cohomological index by Fadell and Rabinowitz \cite{FR-1978}. 

Let $W$ be a Banach space, and let $M \subset W \backslash\{0\}$ be a symmetric set. Denote by
$\bar{M}=M / \mathbb{Z}_2$ the quotient space in which each $u$ and $-u$ are identified. Let
$f: \bar{M} \rightarrow \mathbb{R} P^{\infty}$ be the classifying map of $\bar{M}$, and let
$f^*: H^*\left(\mathbb{R} P^{\infty}\right) \rightarrow H^*(\bar{M})$ be the homomorphism of Alexander-Spanier cohomology rings induced
by $f$. Let
$\omega \in H^1\left(\mathbb{R} P^{\infty}\right)$ be the generator of the cohomology ring $H^*\left(\mathbb{R} P^{\infty}\right) \cong \mathbb{Z}_2[\omega]$, where \(\mathbb{R}P^\infty\) denotes the infinite-dimensional real projective space. The cohomological index of $M$ is then defined by
$$
i(M)= \begin{cases}\sup \left\{m \geq 1: f^{*}\left(\omega^{m-1}\right) \neq 0\right\} & \text { if } M \neq \emptyset ,\\ 0 & \text { if } M=\emptyset.\end{cases}
$$

Now let $\Psi \in C^{1}(W, \mathbb{R})$ be an even functional on $W$ and let $\mathcal{M}^*$ denote the class of symmetric subsets of $W$. Suppose that there exists a constant $c^{*}>0$ such that $\Psi$ satisfies the $(PS)_{c}$ condition for all $c \in\left(0, c^{*}\right)$. Let $\Gamma$ denote the group of odd homeomorphisms of $W$ that are the identity outside the set $\Psi^{-1}((0,c^{*}))$. For $r>0$, denote $S_{r}:=\{u \in W:\|u\|=r\}$. The pseudoindex of $M \in \mathcal{M}^{*}$ related to $i,$ $S_{r}$, and $\Gamma$ is defined by
$$
i^{*}(M)=\min _{\gamma \in \Gamma} i\left(\gamma(M) \cap S_{r}\right).
$$

The following abstract critical point theorem was proved in \cite{Perera CPT}.

\begin{thm}\label{CPT tech thm 1}\cite[Theorem 2.1]{Perera CPT}
    Let $C$ be a compact symmetric subset of $S=\{u \in W:\|u\|=1\}$ with $i(C)=m \geq 1$. Assume that the origin is a strict local minimizer of $\Psi$ and that there exists $R>0$ such that
\begin{equation}\label{CTP main as 1}
\sup _{u \in A} \Psi(u) \leq 0, \quad \sup _{u \in X} \Psi(u)<c^{*}, 
\end{equation}
where $A=\{R u: u \in C\}$ and $X=\{t u: u \in A, 0 \leq t \leq 1\}$. Let $0<r<R$ be so small that
\begin{equation}\label{CTP main as 1.1}
\inf _{u \in S_{r}} \Psi(u)>0, 
\end{equation}
let $\mathcal{M}_{j}^{*}=\left\{M \in \mathcal{M}^{*}: M\right.$ is compact and $\left.i^{*}(M) \geq j\right\}$, and set
$$
c_{j}^{*}:=\inf _{M \in \mathcal{M}_{j}^{*}} \sup _{u \in M} \Psi(u), \quad j=1, \ldots, m.
$$

Then $0<c_{1}^{*} \leq \cdots \leq c_{m}^{*}<c^{*}$, each $c_{j}^{*}$ is a critical value of $\Psi$, and $\Psi$ has $m$ distinct pairs of associated critical points.
\end{thm} 

We next briefly review the construction of eigenvalues via the cohomological index for 
$p$-Laplacian–type operators in an abstract framework. This approach was originally introduced in Perera \cite{Perera Eigenvalue p}. 

Let $(W, \|\cdot\|)$ be a uniformly convex Banach space with its dual space $(W^{*}, \|\cdot\|^{*})$ and duality pairing denoted by $\langle\cdot, \cdot\rangle$. Recall that $f \in C\left(W, W^{*}\right)$ is called a potential operator if there is a functional $F \in$ $C^{1}(W, \mathbb{R})$, called a potential for $f$, such that $F^{\prime}=f$.

Let $p \in(1,+\infty)$ and let $A_{p}$, $B_{p} \in C\left(W, W^{*}\right)$ be two potential operators satisfying the following assumptions:

\setword{$\left(\mathcal{A}_{1}\right)$}{Word:A1} the operator $A_{p}$ is $(p-1)$-homogeneous and odd, i.e., for all $u \in W$ and $t \in \mathbb{R}$, we have that
$$
A_{p}(t u)=|t|^{p-2} t A_{p} u,
$$

\setword{$\left(\mathcal{A}_{2}\right)$}{Word:A2} for all $u, v \in W$, we have that
$$
\langle A_{p} u, v\rangle \leqslant\|u\|^{p-1}\|v\|
$$
and equality holds if and only if $a u=b v$ for some $a, b \geq 0$, with $a^{2}+b^{2} \neq 0$,

\setword{$\left(\mathcal{B}_{1}\right)$}{Word:B1} the operator $B_{p}$ is $(p-1)$-homogeneous and odd, i.e., for all $u \in W$ and $t \in \mathbb{R}$,
$$
B_{p}(t u)=|t|^{p-2} t B_{p} u,
$$

\setword{$\left(\mathcal{B}_{2}\right)$}{Word:B2} for all $u \in W \backslash\{0\}$ we have that
$$
\langle B_{p} u, u\rangle>0
$$
and for all $u, v \in W$ we have that
$$
\langle B_{p} u, v\rangle \leq \langle B_{p} u, u\rangle^{(p-1) / p}\langle B_{p} v, v\rangle^{1 / p},
$$

\setword{$\left(\mathcal{B}_{3}\right)$}{Word:B3} $B_{p}$ is a compact operator. 

Within this framework, we consider the following nonlinear eigenvalue problem
\begin{equation}\label{abst eig pr}
A_{p} u=\lambda B_{p} u \quad \text { in } W^{*}. 
\end{equation}

According to \cite[Theorem 1.3]{Per2021 Eig} (see also \cite[Theorem 4.6]{PAO2010 book}), under the assumptions \ref{Word:A1}, \ref{Word:A2}, \ref{Word:B1}, \ref{Word:B2} and \ref{Word:B3} the nonlinear eigenvalue problem \eqref{abst eig pr} possesses an unbounded sequence of eigenvalues $0<\lambda_{1} \leq \lambda_{2} \leq \ldots \lambda_{m}\longrightarrow+\infty$.

We define the potentials of $A_{p}$ and $B_{p}$ by
\begin{equation}\label{abst pot of AB}
I_{p}(u):=\frac{1}{p}\langle A_{p} u, u\rangle \quad \text { and } \quad J_{p}(u):=\frac{1}{p}\langle B_{p} u, u\rangle, 
\end{equation}
satisfying $I_{p}(0)=0$ and $J_{p}(0)=0$, respectively.

We also define the $C^1$-functional 
\begin{equation}\label{CTP ex func 1}
E(u)=\frac{1}{p J_p(u)}
\end{equation}
and sphere 
\begin{equation*}
S=\left\{u \in W: p I_p(u)=1\right\}.
\end{equation*}

Note that, by \ref{Word:A2}, $pI_p(u)=\langle A_pu,u\rangle=\|u\|^p$, so that $S$ is the unit sphere of $W$. It is well known that the critical values of $E|_{S}$ are exactly the eigenvalues of the eigenvalue problem in \eqref{abst eig pr}, see \cite[Theorem 4.6]{PAO2010 book}.

With this notation, we have the following theorem, which was proved in Perera \cite{Per2021 Eig}.

\begin{thm}\label{CPT tech thm 2}\cite[Theorem 1.3]{Per2021 Eig} If $\lambda_{m}<\lambda_{m+1}$, then the sublevel set of $E$, defined as 
\begin{equation*}
    E^{\lambda_{m}}=\left\{u \in S: E(u) \leq \lambda_{m}\right\},
\end{equation*}
has a compact symmetric subset $C$ of index $m$.
\end{thm} 

We now consider odd potential operators $f,h\in C\left(W, W^{*}\right)$  with potentials $F$ and $H$ satisfying $F(0)=H(0)=0$ (so that $F$ and $H$ are even).

We also consider
a potential operator $ L_p\in C\left(W, W^{*}\right)$
satisfying

\setword{$\left(\mathcal{L}_{1}\right)$}{Word:L1} the operator $L_{p}$ is $(p-1)$-homogeneous and odd, i.e., for all $u \in W$ and $t \in \mathbb{R}$, we have that
$$
L_{p}(t u)=|t|^{p-2} t L_{p}(u).
$$
The potential of $L_{p}$ is defined by
$$
N_{p}(u):=\frac{1}{p}\langle L_{p} u, u\rangle.
$$

For $\lambda>0$, we now consider the equation
\begin{equation}\label{abstract pr 1}
A_{p} u=\lambda h(u)+L_{p} u+f(u) \quad \text { in } W^{*}. 
\end{equation}
For all $u \in W$, we define the associated functional by
\begin{equation}\label{abstract func 1}
\Psi(u):=I_{p}(u)-\lambda H(u)-N_{p}(u)-F(u). 
\end{equation}

We suppose that the following structural assumptions are satisfied:

\setword{$\left(\mathcal{N}_{1}\right)$}{Word:N1} there exists $\eta \in[0,1)$ such that 
$$
0 \leq N_{p}(u) \leqslant \eta I_{p}(u);
$$

\setword{$\left(\mathcal{H}_{1}\right)$}{Word:H1} for some constants $\sigma>0$ and $r\in(p,p_{s_\sharp,\alpha}^{*})$,
$$
H(u) \geq \frac{\sigma}{r}\left(p J_{p}(u)\right)^{r / p} \quad \forall u \in W;
$$

\setword{$\left(\mathcal{H}_{2}\right)$}{Word:H2} $H(u)=\mathrm{o}\left(\|u\|^{p}\right)$ as $u \rightarrow 0$;

\setword{$\left(\mathcal{F}_{1}\right)$}{Word:F1} for some constant $\beta>0$ (here $p_{s_\sharp,\alpha}^{*}>p$ is a fixed exponent),
$$
F(u) \geq \frac{\beta}{p_{s_\sharp,\alpha}^{*}}\left(p J_{p}(u)\right)^{p_{s_\sharp,\alpha}^{*} / p} \quad \forall u \in W;
$$

\setword{$\left(\mathcal{F}_{2}\right)$}{Word:F2}  $ F(u)=\mathrm{o}\left(\|u\|^{p}\right)$ as $u \rightarrow 0$;

\setword{$\left(\mathcal{F}_{3}\right)$}{Word:F3} there exists $c^{*}>0$ such that the variational functional
defined in \eqref{abstract func 1} satisfies the ${(PS)}_{c}$ condition for all $c \in\left(0, c^{*}\right)$. 

We now state our abstract multiplicity theorem.

\begin{thm}\label{main abst thm 1}
    Assume that the assumptions \ref{Word:N1}, \ref{Word:H1},  \ref{Word:H2}, \ref{Word:F1}, \ref{Word:F2}, and \ref{Word:F3} hold. Suppose that
\begin{equation}\label{CPT abs as 1}
\lambda>\frac{r}{\sigma} \sup _{\tau>0}\left[\frac{\lambda_{m}}{p \tau^{r-p}}-\frac{c^{*}}{\tau^{r}}-\frac{\beta \tau^{p_{s_\sharp,\alpha}^{*}-r}}{p_{s_\sharp,\alpha}^{*}}\right]. 
\end{equation}
Then, equation \eqref{abstract pr 1} has $m$ distinct pairs of nontrivial solutions $\pm u_{1}^{\lambda}, \ldots, \pm u_{m}^{\lambda}$.
\end{thm}

\begin{proof} We apply Theorem \ref{CPT tech thm 1}.
  Note first that $\Psi$ is even, since $N_p$, $H$ and $F$ are even. By \ref{Word:N1}, \ref{Word:H2}, \ref{Word:F2}, and the identity $pI_p(u)=\|u\|^p$, we  have
\begin{align*}
    \Psi(u)&=I_{p}(u)-N_p(u)-\lambda H(u)-F(u)\\
    &\geq \frac{1-\eta}{p}\|u\|^{p}+\mathrm{o}\left(\|u\|^{p}\right) \text { as } u \rightarrow 0.
\end{align*}
This means that the origin is a strict local minimizer of $\Psi$, in particular implying \eqref{CTP main as 1.1}.

Since the sequence of eigenvalues of \eqref{abst eig pr} is unbounded, replacing $m$ by the largest index $m'\geq m$ with $\lambda_{m'}=\lambda_m$ (which leaves \eqref{CPT abs as 1} unchanged and only increases the number of solutions), we may assume that $\lambda_{m}<\lambda_{m+1}$. It then follows from Theorem \ref{CPT tech thm 2} that $E^{\lambda_{m}}$ possesses a compact symmetric subset $C$ of index $m$. 

Let $R>0$ and let $A$ and $X$ be as in Theorem \ref{CPT tech thm 1}. By \ref{Word:H1}, \ref{Word:F1}, and \eqref{CTP ex func 1}, we obtain, for every $u \in C \subset E^{\lambda_{m}}$, that
\begin{align*}
H(R u) & \geq \frac{\sigma R^{r}}{r}\left(p J_{p}(u)\right)^{r / p}=\frac{\sigma R^{r}}{r E(u)^{r / p}} \geq \frac{\sigma R^{r}}{r \lambda_{m}^{r / p}}, \\
F(R u) & \geq \frac{\beta R^{p_{s_\sharp,\alpha}^{*}}}{p_{s_\sharp,\alpha}^{*}}\left(p J_{p}(u)\right)^{p_{s_\sharp,\alpha}^{*} / p}=\frac{\beta R^{p_{s_\sharp,\alpha}^{*}}}{p_{s_\sharp,\alpha}^{*} E(u)^{p_{s_\sharp,\alpha}^{*} / p}} \geq \frac{\beta R^{p_{s_\sharp,\alpha}^{*}}}{p_{s_\sharp,\alpha}^{*} \lambda_{m}^{p_{s_\sharp,\alpha}^{*} / p}}.
\end{align*}
Using this together with \ref{Word:N1} and $pI_p(u)=1$ for $u\in C\subset S$, we obtain
\begin{equation}\label{CTP pr ineq 1}
\Psi(R u)=\frac{R^{p}}{p}-N_p(R u)-\lambda H(R u)-F(R u) \leq \frac{R^{p}}{p}-\frac{\lambda \sigma R^{r}}{r \lambda_{m}^{r / p}}-\frac{\beta R^{p_{s_\sharp,\alpha}^{*}}}{p_{s_\sharp,\alpha}^{*} \lambda_{m}^{p_{s_\sharp,\alpha}^{*} / p}}. 
\end{equation}
Moreover, by \ref{Word:H1} and \ref{Word:F1}, we have $\sigma>0$, $\beta>0$, and $p_{s_\sharp,\alpha}^{*}>r>p$. Therefore, it follows from \eqref{CTP pr ineq 1} that the first inequality in \eqref{CTP main as 1} holds, provided that $R$ is sufficiently large.

Every element of $X$ is of the form $tRu$ with $u \in C$ and $0 \leq t \leq 1$, and for such elements inequality \eqref{CTP pr ineq 1} (with $R$ replaced by $tR$) yields
\begin{equation}\label{CTP pr ineq 2}
\Psi(t R u) \leq \frac{t^{p} R^{p}}{p}-\frac{\lambda \sigma t^{r} R^{r}}{r \lambda_{m}^{r / p}}-\frac{\beta t^{p_{s_\sharp,\alpha}^{*}}R^{p_{s_\sharp,\alpha}^{*}}}{p_{s_\sharp,\alpha}^{*} \lambda_{m}^{p_{s_\sharp,\alpha}^{*} / p}}=\frac{\tau^{p}}{p} \lambda_{m}-\frac{\lambda \sigma \tau^{r}}{r}-\frac{\beta \tau^{p_{s_\sharp,\alpha}^{*}}}{p_{s_\sharp,\alpha}^{*}}, 
\end{equation}
where we set $\tau=t R / \lambda_{m}^{1 / p}$. The right-hand side of \eqref{CTP pr ineq 2} attains its supremum over all $\tau \geq 0$ at some $\tau_{0}>0$. Consequently, from \eqref{CTP pr ineq 2} we deduce
\begin{equation}\label{CTP pr ineq 3}
\sup _{u \in X} \Psi(u) \leq \frac{\tau_{0}^{p}}{p} \lambda_{m}-\frac{\lambda \sigma \tau_{0}^{r}}{r}-\frac{\beta \tau_0^{p_{s_\sharp,\alpha}^{*}}}{p_{s_\sharp,\alpha}^{*}}.
\end{equation}
Let
\begin{align*}
\nu_{m} & :=\frac{r}{\sigma} \sup _{\tau>0}\left[\frac{\lambda_{m}}{p \tau^{r-p}}-\frac{c^{*}}{\tau^{r}}-\frac{\beta \tau^{p_{s_\sharp,\alpha}^{*}-r}}{p_{s_\sharp,\alpha}^{*}}\right].
\end{align*}
Then we have
\begin{align*}
\nu_{m} &  \geq \frac{r}{\sigma}\left[\frac{\lambda_{m}}{p \tau_{0}^{r-p}}-\frac{c^{*}}{\tau_{0}^{r}}-\frac{\beta \tau_0^{p_{s_\sharp,\alpha}^{*}-r}}{p_{s_\sharp,\alpha}^{*}}\right],
\end{align*}
and consequently
\begin{equation}\label{CTP pr ineq 4}
\frac{\tau_{0}^{p}}{p} \lambda_{m}-\frac{\nu_{m} \sigma \tau_{0}^{r}}{r}-\frac{\beta \tau_0^{p_{s_\sharp,\alpha}^{*}}}{p_{s_\sharp,\alpha}^{*}} \leq c^{*}. 
\end{equation}
Finally, since $\lambda>\nu_{m}$ by \eqref{CPT abs as 1} and $\tau_0>0$, combining \eqref{CTP pr ineq 3} and \eqref{CTP pr ineq 4} we derive
\begin{equation*}
\sup _{u \in X} \Psi(u) < c^*.
\end{equation*}
This establishes the second inequality in \eqref{CTP main as 1}. Hence, we can apply Theorem \ref{CPT tech thm 1} and obtain $m$ distinct pairs of nontrivial critical points of $\Psi$.
\end{proof}
Next, we consider the equation
\begin{equation}\label{abstract pr 2}
A_{p} u=\lambda B_p(u)+L_{p} u+f(u) \quad \text { in } W^{*},
\end{equation}
where $f\in C(W,W^*)$ is an odd potential operator with associated potential
$F\in C^1(W,\mathbb{R})$, satisfying $F'=f$, $F(0)=0$, and assumptions $(\mathcal{F}_{1})$ and $(\mathcal{F}_{2})$.
The corresponding functional is defined by 
\begin{equation}\label{abstract func 2}
\Phi(u):=I_{p}(u)-\lambda J_{p}(u)-N_{p}(u)-F(u)
\end{equation}
for all $u\in W.$  We assume that the following condition holds:

\setword{$\left(\mathcal{F}_{3}^\prime\right)$}{Word:F3prime} there exists $c^{*}>0$ such that the variational functional
defined in \eqref{abstract func 2} satisfies the ${(PS)}_{c}$ condition for all $c \in\left(0, c^{*}\right)$. 

Then we have the following result, which is \cite[Theorem 1.3]{DPSV25p}; its proof there uses the exponent in \ref{Word:F1} only through the inequality $p_{s_\sharp,\alpha}^{*}>p$, and hence carries over verbatim to the present setting.

\begin{thm}\label{main abst thm 2}
   Assume that the assumptions \ref{Word:N1}, \ref{Word:F1}, \ref{Word:F2}, and \ref{Word:F3prime} are satisfied. Suppose that
\begin{equation}\label{abst thm 2 cond}
\lambda_{l}-\beta^{p / p_{s_\sharp,\alpha}^{*}}\left(\frac{p p_{s_\sharp,\alpha}^{*} c^{*}}{p_{s_\sharp,\alpha}^{*}-p}\right)^{1-p /p_{s_\sharp,\alpha}^{*}}<\lambda<\lambda_{l}=\cdots=\lambda_{l+m-1} 
\end{equation}
for some $l, m \geq 1$.
Then, there exists $\eta_{0}\in(0,1)$, depending only on $A_p, B_p, p, \beta, c^*, \lambda$ and $l$, such that if $\eta \in\left[0, \eta_{0}\right]$, then equation \eqref{abstract pr 2} has $m$ distinct pairs of nontrivial solutions $\pm u_{1}^{\lambda}, \ldots, \pm u_{m}^{\lambda}$.
\end{thm}

\section{Critical PS Level}

In the following, we will prove Theorems \ref{main result 1} and \ref{main result 2} by applying Theorems \ref{main abst thm 2} and \ref{main abst thm 1}, respectively. First, we state the definitions of solutions for problems \eqref{main pr 1} and \eqref{main pr 2}.

\begin{definition}\label{WS problem1}
A weak solution of problem \eqref{main pr 1}
is a function $u\in X_p(\Omega)$ such that
\begin{align*}
&\int_{[0,1]}\mathcal B_{s,p}(u,v)\,d\mu^+(s)
-\int_{[0,\bar{s}]}\mathcal B_{s,p}(u,v)\,d\mu^-(s)=\lambda\int_\Omega |u|^{p-2}uv\,dx
+\int_\Omega
\frac{|u|^{p_{s_\sharp,\alpha}^*-2}uv}
{|x|^\alpha}\,dx,
\end{align*}
for all $v\in X_p(\Omega)$.
\end{definition}
Note that solutions of the problem \eqref{main pr 1} coincide with the critical points of the functional $\mathcal{E}: X_{p}(\Omega) \rightarrow \mathbb{R}$ given by
\begin{equation}\label{EL func 1}
\mathcal{E}(u)=\frac{1}{p}\left[\rho_{p}(u)\right]^{p}-\frac{1}{p} \int_{[0, \bar{s}]}[u]_{s, p}^{p} d \mu^{-}(s)-\frac{\lambda}{p} \int_{\Omega}|u|^{p} d x-\frac{1}{p_{s_\sharp,\alpha}^{*}} \int_{\Omega}\frac{|u|^{p_{s_\sharp,\alpha}^{*}}}{|x|^{\alpha}} d x. 
\end{equation}

\begin{definition}\label{WS problem2}
A weak solution of problem \eqref{main pr 2}
is a function $u\in X_p(\Omega)$ such that
\begin{align*}
&\int_{[0,1]}\mathcal B_{s,p}(u,v)\,d\mu^+(s)
-\int_{[0,\bar{s}]}\mathcal B_{s,p}(u,v)\,d\mu^-(s)\\
&=\lambda\int_\Omega |u|^{r-2}uv\,dx
+\int_\Omega
\frac{|u|^{p_{s_\sharp,\alpha}^*-2}uv}
{|x|^\alpha}\,dx,
\end{align*}
for all $v\in X_p(\Omega)$.
\end{definition}
Here, solutions of the problem \eqref{main pr 2} coincide with the critical points of the functional $\mathcal{G}: X_{p}(\Omega) \rightarrow \mathbb{R}$ given by
\begin{equation}\label{EL func 2}
\mathcal{G}(u)=\frac{1}{p}\left[\rho_{p}(u)\right]^{p}-\frac{1}{p} \int_{[0, \bar{s}]}[u]_{s, p}^{p} d \mu^{-}(s)-\frac{\lambda}{r} \int_{\Omega}|u|^{r} d x-\frac{1}{p_{s_\sharp,\alpha}^{*}} \int_{\Omega}\frac{|u|^{p_{s_\sharp,\alpha}^{*}}}{|x|^{\alpha}} d x. 
\end{equation}

Now, to make use of the abstract setting introduced in Section 3, we choose
\begin{align}\label{choice pr}
\begin{split}
    & W:=X_{p}(\Omega), \quad A_{p} u:=\int_{[0,1]}(-\Delta)_{p}^{s} u d \mu^{+}(s), \quad L_{p} u:=\int_{[0,1]}(-\Delta)_{p}^{s} u d \mu^{-}(s), \\
& B_{p} u:=|u|^{p-2} u,  \quad h(u):=|u|^{r-2} u, \quad \text { and } \quad f(u):=\frac{|u|^{p_{s_\sharp,\alpha}^{*}-2} u }{|x|^{\alpha}} . 
\end{split}
\end{align}
The corresponding potentials are given by
\begin{align}\label{choice func}
\begin{split}
    & I_{p}(u)=\frac{1}{p} \int_{[0,1]}[u]_{s, p}^{p} d \mu^{+}(s), \quad N_{p}(u)=\frac{1}{p} \int_{[0,1]}[u]_{s, p}^{p} d \mu^{-}(s), \\
& J_{p}(u)=\frac{1}{p} \int_{\Omega}|u|^{p} d x,  \quad H(u)=\frac{1}{r} \int_{\Omega}|u|^{r} d x, \quad \text { and } \quad F(u)=\frac{1}{p_{s_\sharp,\alpha}^{*}} \int_{\Omega}\frac{|u|^{p_{s_\sharp,\alpha}^{*}} }{|x|^{\alpha}} d x,
\end{split}
\end{align}
respectively. 

With these notations, the functionals defined in \eqref{EL func 1} and \eqref{EL func 2} coincide exactly with those defined in \eqref{abstract func 2} and \eqref{abstract func 1}, respectively.

We now verify the abstract hypotheses introduced in Section~3 for the operators and functionals defined in \eqref{choice pr} and \eqref{choice func}. The uniform convexity of $X_p(\Omega)$ follows from Lemma~\ref{uniform prop}. By \cite[Lemmas~5.1 and~5.2]{DPSV25p}, the operators $A_p$ and $B_p$ are continuous from $W$ into $W^*$. Moreover, a direct computation yields
\[
I_p'(u)=A_pu
\quad\text{and}\quad
J_p'(u)=B_pu.
\]
Furthermore, by \cite[Lemma~5.5 and Corollary~5.6]{DPSV25p}, $L_p$ is a continuous potential operator, and its $(p-1)$-homogeneity and oddness follow directly from its definition. Thus, \ref{Word:L1} holds.

The verification of assumptions \ref{Word:A1}, \ref{Word:A2}, \ref{Word:B1}, \ref{Word:B2}
and \ref{Word:B3} can be found in \cite[Section~5]{DPSV25p}. Finally, by \eqref{measure2} and Lemma~\ref{reabsorb property}, we have
\[
N_p(u)=\frac{1}{p}\int_{[0,\bar{s})}
[u]_{s,p}^p\,d\mu^-(s)
\leq c_0\gamma I_p(u),
\]
so that \ref{Word:N1} holds with
\begin{equation}\label{eta gamma}
\eta=c_0\gamma,
\end{equation}
provided that $c_0\gamma<1$. Therefore, it remains to verify the assumptions \ref{Word:F1}, \ref{Word:F2}, \ref{Word:F3}, \ref{Word:F3prime}, \ref{Word:H1}, and \ref{Word:H2}, as well as the fact that $f \in C\left(W, W^{*}\right)$ is an odd potential operator.

First, note that for all $u, v \in X_{p}(\Omega)$, we have
\begin{equation*}
    \langle f(u), v\rangle=\int_{\mathbb{R}^{N}}\frac{|u(x)|^{p_{s_\sharp,\alpha}^{*}-2} u(x) v(x)}{|x|^{\alpha}} d x.
\end{equation*}
\begin{lem}\label{f is pot oper lem}
    $f$ is continuous from $X_p(\Omega)$ to $X_p(\Omega)^{*}$.
\end{lem} 

\begin{proof}
For brevity, we write $q:=p_{s_\sharp,\alpha}^{*}$ and $\|w\|_{q,\alpha}:=\left(\int_{\Omega}|w|^{q}|x|^{-\alpha}dx\right)^{1/q}$. By Proposition \ref{HS embedding lem}, there exists $C_\star=C_\star(N,\Omega,p,s_\sharp,\alpha,\mu)>0$ such that
\begin{equation}\label{HS emb const}
\|w\|_{q,\alpha}\leq C_\star\,\rho_p(w)\quad\text{for all } w\in X_p(\Omega).
\end{equation}
    Applying Hölder’s inequality with exponents $q/(q-1)$ and $q$ with respect to the measure $|x|^{-\alpha}dx$, and using \eqref{HS emb const}, we obtain
\begin{align*}
|\langle f(u), v\rangle| &\leq \int_{\Omega} \frac{|u(x)|^{q-1}|v(x)|}{|x|^{\alpha}}d x \leq \|u\|_{q,\alpha}^{q-1}\|v\|_{q,\alpha}\leq C_\star^{q}\left[\rho_{p}(u)\right]^{q-1} \rho_{p}(v),
\end{align*}
so that $f(u)\in X_p(\Omega)^*$.

To prove continuity, let $u_n\to u$ in $X_p(\Omega)$. By \eqref{HS emb const}, $u_n\to u$ in $L^{q}(\Omega,|x|^{-\alpha}dx)$. Since the Nemytskii operator $w\mapsto|w|^{q-2}w$ is continuous from $L^{q}(\Omega,|x|^{-\alpha}dx)$ into $L^{q/(q-1)}(\Omega,|x|^{-\alpha}dx)$, we have $g_n:=|u_n|^{q-2}u_n-|u|^{q-2}u\to0$ in $L^{q/(q-1)}(\Omega,|x|^{-\alpha}dx)$. Hence, by Hölder’s inequality and \eqref{HS emb const},
$$
\|f(u_n)-f(u)\|_{X_p(\Omega)^*}=\sup_{\rho_p(v)\leq1}\left|\int_\Omega\frac{g_n v}{|x|^\alpha}dx\right|\leq C_\star\left(\int_\Omega\frac{|g_n|^{q/(q-1)}}{|x|^\alpha}dx\right)^{(q-1)/q}\to0.
$$
This completes the proof.
\end{proof}

\begin{cor}
    $f$ is an odd potential operator.
\end{cor} 
\begin{proof}
    According to Lemma \ref{f is pot oper lem}, we have $f \in C\left(X_p(\Omega), X_p(\Omega)^{*}\right)$. A potential of $f$ is given by
\begin{equation}\label{F is pot 1}
F(u):=\frac{1}{p_{s_\sharp,\alpha}^{*}} \int_{\Omega}\frac{|u|^{p_{s_\sharp,\alpha}^{*}} }{|x|^{\alpha}} d x.
\end{equation}

Indeed, $F\in C^1(X_p(\Omega),\mathbb{R})$ with $F'=f$ by standard arguments, using \eqref{HS emb const}. The fact that $f$ is odd is clear. In the same way, using the continuous embedding $X_p(\Omega)\hookrightarrow L^r(\Omega)$ of Proposition \ref{embedding lem} (recall that $r<p_{s_\sharp,\alpha}^{*}\leq p_{s_\sharp}^{*}$), $h$ is an odd potential operator with potential $H$.
\end{proof}

Before proving \ref{Word:F1}, we set
\begin{equation}\label{tech F1 0}
    V_{\alpha}(\Omega)=\int_{\Omega}|x|^{\alpha p/(p_{s_\sharp,\alpha}^{*}-p)}dx=\int_{\Omega}|x|^{\alpha (N-p s_{\sharp})/(p s_\sharp-\alpha)}dx.
\end{equation}
Then, using Hölder’s inequality with exponents $p_{s_\sharp,\alpha}^{*} / p$ and $p_{s_\sharp,\alpha}^{*} /(p_{s_\sharp,\alpha}^{*}-p)$, we obtain, for any $u \in X_{p}(\Omega)$, 
\begin{equation}\label{tech F1 1}
\int_{\Omega}|u|^{p} d x \leq V_{\alpha}(\Omega)^{(p s_\sharp-\alpha) /(N-\alpha)}\left(\int_{\Omega} \frac{|u|^{p_{s_\sharp,\alpha}^{*}}}{|x|^{\alpha}} d x\right)^{p / p_{s_\sharp,\alpha}^{*}}.  
\end{equation}

Now, using \eqref{abst pot of AB}, \eqref{F is pot 1}, and \eqref{tech F1 1}, we obtain that
\begin{align*}
F(u)&-\frac{\beta}{p_{s_\sharp,\alpha}^{*}}\left(p J_{p}(u)\right)^{p_{s_\sharp,\alpha}^{*} / p}  =\frac{1}{p_{s_\sharp,\alpha}^{*}} \int_{\mathbb{R}^{N}}\frac{|u(x)|^{p_{s_\sharp,\alpha}^{*}}}{|x|^{\alpha}} d x-\frac{\beta}{p_{s_\sharp,\alpha}^{*}}\langle B_{p} u, u\rangle^{p_{s_\sharp,\alpha}^{*} / p} \\
& =\frac{1}{p_{s_\sharp,\alpha}^{*}} \int_{\Omega}\frac{|u(x)|^{p_{s_\sharp,\alpha}^{*}}}{|x|^{\alpha}} d x-\frac{\beta}{p_{s_\sharp,\alpha}^{*}}\left(\int_{\Omega}|u(x)|^{p} d x\right)^{p_{s_\sharp,\alpha}^{*} / p}\\
&\geq \frac{1}{p_{s_\sharp,\alpha}^{*}} \int_{\Omega}\frac{|u(x)|^{p_{s_\sharp,\alpha}^{*}}}{|x|^{\alpha}} d x-\frac{\beta}{p_{s_\sharp,\alpha}^{*}}V_\alpha(\Omega)^{(p s_\sharp-\alpha)/(N-p s_\sharp)}\left(\int_{\Omega}\frac{|u(x)|^{p_{s_\sharp,\alpha}^{*}}}{|x|^{\alpha}} d x\right).
\end{align*}
Hence, by choosing
\begin{equation}\label{tech F1 2}
\beta:=\frac{1}{V_\alpha(\Omega)^{(p s_\sharp-\alpha)/(N-p s_\sharp)}}, 
\end{equation}
we establish \ref{Word:F1}.

Next, we demonstrate the validity of \ref{Word:F2}. 
First, applying Proposition \ref{HS embedding lem} and \cite[Theorem 3.2]{DPSV25p}, we obtain, for all $s \in\left[s_{\sharp}, 1\right]$,
\begin{equation*}
    \left(\int_{\Omega}\frac{|u|^{p_{s_\sharp,\alpha}^{*}} }{|x|^{\alpha}} d x\right)^{1/p_{s_\sharp,\alpha}^{*}} \leq C_{1}[u]_{s_{\sharp}, p} \leq C_{2}[u]_{s, p},
\end{equation*}
for suitable $C_{1}=C_{1}\left(N, s_{\sharp}, \Omega, p\right)>0$ and $C_{2}=C_{2}\left(N, s_{\sharp}, \Omega, p\right)>0$.
Integrating over $s$ gives
\begin{equation*}
    \mu^{+}\left([s_{\sharp}, 1]\right) \left(\int_{\Omega}\frac{|u|^{p_{s_\sharp,\alpha}^{*}} }{|x|^{\alpha}} d x\right)^{p/p_{s_\sharp,\alpha}^{*}}\leq C_{2}^{p} \int_{[s_{\sharp}, 1]}[u]_{s, p}^{p} d \mu^{+}(s) \leq \left[C_{2} \rho_{p}(u)\right]^{p}.
\end{equation*}
From this and \eqref{F is pot 1}, it follows that
\begin{equation*}
    |F(u)| \leq C_{3}[\rho_p(u)]^{p_{s_\sharp,\alpha}^{*} }
\end{equation*}
for some $C_{3}=C_{3}\left(N, s_{\sharp}, \Omega, p, \mu\right)>0$.  Thus, we conclude that \ref{Word:F2} is satisfied.

 Regarding \ref{Word:H1}, we apply Hölder’s inequality and obtain
\begin{align*}
& H(u) \geq \frac{1}{r|\Omega|^{r / p-1}}\left(\int_{\Omega}|u|^{p} d x\right)^{r / p}=\frac{1}{r|\Omega|^{r / p-1}}\left(p J_{p}(u)\right)^{r / p} . \\
\end{align*}
Hence, taking 
\begin{equation}\label{tech F1 3}
\sigma:=\frac{1}{|\Omega|^{r / p-1}}, 
\end{equation}
verifies \ref{Word:H1}.

Moreover, since $p<r<p_{s_\sharp,\alpha}^{*}$, \ref{Word:H2} follows from the Sobolev embedding given in Proposition \ref{embedding lem}.

In order to apply Lemma \ref{BL lemma} to the Palais--Smale sequences associated with the functionals $\mathcal{E}$ and $\mathcal{G}$, we first establish the almost everywhere convergence of the gradients whenever $\mu^+(\{1\})>0$. The proof is inspired by Aikyn et al. \cite[Lemma 5.2]{AGKR26}, which is based on
the technique of Boccardo and Murat \cite{BM92}. However, owing to
the presence of the signed measure $\mu$, we first establish the compactness of the integrated contributions corresponding to the fractional orders in $[0,1)$.
\begin{lem}\label{lem grad cgt}
Assume that $\mu^+(\{1\})>0$. Let $(u_k)$ be a bounded Palais--Smale sequence associated with either $\mathcal{E}$ or
$\mathcal{G}$ such that
\[
u_k\rightharpoonup u
\quad\text{in }X_p(\Omega).
\]
Then, up to a subsequence,
\[
\nabla u_k\to\nabla u
\quad\text{a.e. in }\Omega.
\]
\end{lem}

\begin{proof}
Set $a:=\mu^+(\{1\})>0$, $q:=p_{s_\sharp,\alpha}^*$, and
$\mathcal{A}_p(\xi):=|\xi|^{p-2}\xi$. We write $t=p$ or $t=r$ according to whether $(u_k)$ is a Palais--Smale sequence associated with $\mathcal{E}$ or $\mathcal{G}$, respectively. Since
\[
a\|\nabla u_k\|_{L^p(\Omega)}^p
\leq \rho_p(u_k)^p\leq C,
\]
and $\Omega$ has Lipschitz boundary and the functions in $X_p(\Omega)$ vanish a.e. in $\mathbb R^N\setminus\Omega$, it follows that $(u_k)$ is bounded in $W_0^{1,p}(\Omega)$. Hence, up to a subsequence,
\[
\begin{aligned}
u_k&\rightharpoonup u
&&\text{in }W_0^{1,p}(\Omega),\\
u_k&\to u
&&\text{in }L^p(\Omega),\\
u_k&\to u
&&\text{a.e. in }\Omega.
\end{aligned}
\]
By the compact embedding of fractional Sobolev spaces, with the zero extensions in the exterior of $\Omega$, we have
\[
[u_k-u]_{s,p}\to0
\quad\text{for every fixed }s\in[0,1).
\]
Moreover, by \cite[Theorem 3.2]{DPSV25p}, there exists a constant $C>0$, independent of $s$ and $k$, such that
\[
[u_k-u]_{s,p}^p
\leq C\|\nabla(u_k-u)\|_{L^p(\Omega)}^p
\leq C
\]
for every $s\in[0,1)$. Since $\mu^\pm$ are finite measures,
the dominated convergence theorem yields
\begin{equation}\label{nonlocal strong conv}
\lim_{k\to\infty}
\int_{[0,1)}[u_k-u]_{s,p}^p
\,d\mu^\pm(s)=0.
\end{equation}
Now, define the truncation function
\[
T_1(z):=\max\{-1,\min\{z,1\}\},
\qquad z\in\mathbb{R},
\]
and set $w_k:=T_1(u_k-u)$. Since $T_1$ is Lipschitz continuous with Lipschitz constant one and $T_1(0)=0$, we have
\[
[w_k]_{s,p}\leq [u_k-u]_{s,p}
\quad\text{for every }s\in[0,1].
\]
Consequently, $(w_k)$ is bounded in $X_p(\Omega)$. Moreover, since $w_k\to0$ strongly in $L^p(\Omega)$ and $(w_k)$ is bounded in $W_0^{1,p}(\Omega)$, we have
\[
w_k\rightharpoonup0
\quad\text{in }W_0^{1,p}(\Omega).
\]
Since $(u_k)$ is a Palais--Smale sequence, testing the corresponding derivative with $w_k$ and recalling that $\mu^-(\{1\})=0$, we obtain
\begin{align}
&a\int_\Omega
\mathcal{A}_p(\nabla u_k)\cdot\nabla w_k\,dx
+\int_{[0,1)}
\mathcal{B}_{s,p}(u_k,w_k)\,d\mu(s)
\nonumber\\
&\qquad=
\lambda\int_\Omega |u_k|^{t-2}u_kw_k\,dx
+\int_\Omega
\frac{|u_k|^{q-2}u_kw_k}{|x|^\alpha}\,dx
+o(1).
\label{truncation PS eq}
\end{align}
By H\"older's inequality, Lemma \ref{reabsorb property}, the boundedness of $(u_k)$ in $X_p(\Omega)$, and \eqref{nonlocal strong conv}, we have
\begin{align*}
\left|
\int_{[0,1)}
\mathcal{B}_{s,p}(u_k,w_k)\,d\mu^\pm(s)
\right|
&\quad\leq
\left(
\int_{[0,1)}[u_k]_{s,p}^p\,d\mu^\pm(s)
\right)^{(p-1)/p}
\left(
\int_{[0,1)}[w_k]_{s,p}^p\,d\mu^\pm(s)
\right)^{1/p}\\
&\quad\leq C
\left(
\int_{[0,1)}[u_k-u]_{s,p}^p\,d\mu^\pm(s)
\right)^{1/p}
\longrightarrow0.
\end{align*}
On the other hand, since $|w_k|\leq1$, $w_k\to0$ a.e. in $\Omega$, and $\alpha<N$, the dominated convergence theorem gives
\[
\int_\Omega |w_k|^t\,dx\to0
\quad\text{and}\quad
\int_\Omega\frac{|w_k|^q}{|x|^\alpha}\,dx\to0.
\]
Consequently, by H\"older's inequality and Propositions \ref{embedding lem} and \ref{HS embedding lem}, we obtain
\begin{align*}
\left|
\lambda\int_\Omega |u_k|^{t-2}u_kw_k\,dx
\right|
&\leq
|\lambda|\|u_k\|_{L^t(\Omega)}^{t-1}
\|w_k\|_{L^t(\Omega)}
\longrightarrow0
\end{align*}
and
\begin{align*}
\left|
\int_\Omega
\frac{|u_k|^{q-2}u_kw_k}{|x|^\alpha}\,dx
\right|
&\leq
\left(
\int_\Omega\frac{|u_k|^q}{|x|^\alpha}\,dx
\right)^{(q-1)/q}
\left(
\int_\Omega\frac{|w_k|^q}{|x|^\alpha}\,dx
\right)^{1/q}\\
&\longrightarrow0.
\end{align*}
Combining the above estimates with \eqref{truncation PS eq}, we obtain
\[
\int_\Omega
\mathcal{A}_p(\nabla u_k)\cdot\nabla w_k\,dx
\longrightarrow0.
\]
Furthermore, since $w_k\rightharpoonup0$ in $W_0^{1,p}(\Omega)$, we have
\[
\int_\Omega
\mathcal{A}_p(\nabla u)\cdot\nabla w_k\,dx
\longrightarrow0.
\]
Consequently, using the definition of $w_k$, we obtain
\begin{equation}\label{grad monotonicity}
\int_{\{|u_k-u|<1\}}
\big(
\mathcal{A}_p(\nabla u_k)
-\mathcal{A}_p(\nabla u)
\big)
\cdot(\nabla u_k-\nabla u)\,dx
\longrightarrow0.
\end{equation}
Set
\[
D_k(x):=
\big(
\mathcal{A}_p(\nabla u_k)
-\mathcal{A}_p(\nabla u)
\big)
\cdot(\nabla u_k-\nabla u).
\]
By the monotonicity of $\mathcal{A}_p$, we have $D_k\geq0$. Hence, by \eqref{grad monotonicity}, up to a further subsequence,
\[
D_k\chi_{\{|u_k-u|<1\}}\to0
\quad\text{a.e. in }\Omega.
\]
Since $u_k\to u$ a.e. in $\Omega$, we deduce that
\[
D_k\to0
\quad\text{a.e. in }\Omega.
\]
Finally, recalling Simon's inequalities
\[
\big(\mathcal{A}_p(\xi)-\mathcal{A}_p(\eta)\big)
\cdot(\xi-\eta)
\geq
\begin{cases}
C_p|\xi-\eta|^p,
& p\geq2,\\[4pt]
\displaystyle
C_p\frac{|\xi-\eta|^2}
{(|\xi|+|\eta|)^{2-p}},
& 1<p<2,
\end{cases}
\]
we conclude that
\[
\nabla u_k\to\nabla u
\quad\text{a.e. in }\Omega.
\]
This completes the proof.
\end{proof}

Next, we prove the validity of \ref{Word:F3prime}. We state the following result, whose proof follows the ideas of Proposition 5.10 in \cite{DPSV25p}.

\begin{lem}\label{PS condition lem1}
    Let $\theta_{0} \in(0,1)$ and
\begin{equation}\label{bound for level 1}
c^{*}:=\frac{ps_{\sharp}-\alpha}{p(N-\alpha)}\left(\left(1-\theta_{0}\right) \mathcal{S}_\alpha(p)\right)^{(N-\alpha) / (ps_{\sharp}-\alpha)}.
\end{equation}
Then, there exists $\gamma_{0}>0$, depending on $N, \Omega, p, s_{\sharp}, \alpha$ and $\theta_{0}$, such that if $\gamma \in\left[0, \gamma_{0}\right]$ and $c \in$ $\left(0, c^{*}\right)$, then the functional in \eqref{EL func 1} satisfies the $(P S)_{c}$ condition.
\end{lem}
\begin{proof}
Throughout the proof, we write $\mathcal A_p(\xi):=|\xi|^{p-2}\xi$ for $\xi\in\mathbb R$ or $\xi\in\mathbb R^N$,
as appropriate, and we assume $c_0\gamma<1$. Let $c \in\left(0, c^{*}\right)$ and let $(u_{n}) \subset X_{p}(\Omega)$ be a $(PS)_c$ sequence of $\mathcal{E}$, i.e.,
\begin{align}\label{E tends c}
\lim _{n \rightarrow+\infty} \mathcal{E}\left(u_{n}\right) & =\lim _{n \rightarrow+\infty} \Bigg[\frac{1}{p}\left[\rho_{p}\left(u_{n}\right)\right]^{p}-\frac{1}{p} \int_{[0, \bar{s}]}\left[u_{n}\right]_{s, p}^{p} d \mu^{-}(s)\\
&-\frac{\lambda}{p} \int_{\Omega}\left|u_{n}\right|^{p} d x-\frac{1}{p_{s_{\sharp},\alpha}^{*}} \int_{\Omega}\frac{\left|u_{n}\right|^{p_{s_{\sharp},\alpha}^{*}}}{|x|^\alpha} d x\Bigg]=c  \nonumber
\end{align}
and
\begin{align}\label{deriv of E}
\lim_{n\to+\infty}
\sup_{\rho_p(v)\leq1}
\left|\langle\mathcal E'(u_n),v\rangle\right|
&=\lim_{n\to+\infty}
\sup_{\rho_p(v)\leq1}
\Bigg|
\int_{[0,1]}\mathcal B_{s,p}(u_n,v)\,d\mu^+(s)
\nonumber\\
&\qquad
-\int_{[0,\bar{s}]}
\mathcal B_{s,p}(u_n,v)\,d\mu^-(s)
\\
&\qquad
-\lambda\int_\Omega |u_n|^{p-2}u_nv\,dx
-\int_\Omega
\frac{|u_n|^{p_{s_\sharp,\alpha}^*-2}u_nv}
{|x|^\alpha}\,dx
\Bigg|=0.
\nonumber
\end{align}
Choosing $v:=u_{n}$ in the expression of $\langle \mathcal{E}^{\prime}\left(u_{n}\right), v\rangle$, we obtain
\begin{align*}
\langle \mathcal{E}^{\prime}\left(u_{n}\right), u_n\rangle &=\left[\rho_{p}\left(u_{n}\right)\right]^{p}-\int_{[0, \bar{s}]}\left[u_{n}\right]_{s, p}^{p} d \mu^{-}(s)  -\lambda \int_{\Omega}\left|u_{n}\right|^{p} d x-\int_{\Omega}\frac{\left|u_{n}\right|^{p_{s_{\sharp},\alpha}^{*}}}{|x|^\alpha} d x \\
&=  p \mathcal{E}\left(u_{n}\right)+\left(\frac{p}{p_{s_{\sharp},\alpha}^{*}}-1\right) \int_{\Omega}\frac{\left|u_{n}\right|^{p_{s_{\sharp},\alpha}^{*}}}{|x|^\alpha} d x.
\end{align*}
Since, by \eqref{deriv of E}, $|\langle \mathcal{E}^{\prime}\left(u_{n}\right), u_n\rangle|\leq \rho_p(u_n)$ for large $n$, using \eqref{E tends c} we obtain for large $n$ that
\begin{equation}\label{bound for un 1}
\int_{\Omega}\frac{\left|u_{n}\right|^{p_{s_{\sharp},\alpha}^{*}}}{|x|^\alpha} d x \leq  \frac{p_{s_{\sharp},\alpha}^{*}\left(p(c+1)+\rho_p(u_n)\right)}{p_{s_{\sharp},\alpha}^{*}-p}=\frac{(N-\alpha)\left(p(c+1)+\rho_p(u_n)\right)}{ps_\sharp-\alpha}.
\end{equation}
Furthermore, by \eqref{tech F1 1} and \eqref{bound for un 1}, we have that
\begin{align}\label{bound for un 2}
\int_{\Omega}|u_n|^{p} d x &\leq V_{\alpha}(\Omega)^{(p s_\sharp-\alpha) /(N-\alpha)}\left(\int_{\Omega} \frac{|u_n|^{p_{s_\sharp,\alpha}^{*}}}{|x|^{\alpha}} d x\right)^{p / p_{s_\sharp,\alpha}^{*}} \\
&\leq V_{\alpha}(\Omega)^{(p s_\sharp-\alpha) /(N-\alpha)}\left(\frac{(N-\alpha)\left(p(c+1)+\rho_p(u_n)\right)}{ps_\sharp-\alpha}\right)^{p / p_{s_\sharp,\alpha}^{*}}. \nonumber
\end{align}
Moreover, using Lemma \ref{reabsorb property}, we get
\begin{equation}\label{bound for un 3}
\left[\rho_{p}\left(u_{n}\right)\right]^{p}-\int_{[0, \bar{s}]}\left[u_{n}\right]_{s, p}^{p} d \mu^{-}(s) \geqslant\left(1-c_0 \gamma\right)\left[\rho_{p}\left(u_{n}\right)\right]^{p}.
\end{equation}
Hence, combining \eqref{bound for un 1}, \eqref{bound for un 2} and \eqref{bound for un 3} with \eqref{E tends c}, we obtain for large $n$ that
$$
\frac{1-c_0\gamma}{p}\left[\rho_{p}\left(u_{n}\right)\right]^{p}\leq C\left(1+\rho_p(u_n)+\left[\rho_p(u_n)\right]^{p/p_{s_\sharp,\alpha}^{*}}\right)
$$
for some $C>0$ independent of $n$. Since $p>1>p/p_{s_\sharp,\alpha}^{*}$ and $1-c_0 \gamma>0$, we deduce that $\rho_{p}\left(u_{n}\right)$ is uniformly bounded.

Consequently, by Lemma \ref{uniform prop} (reflexivity) and Proposition \ref{embedding lem}, there exists $u \in X_{p}(\Omega)$ such that, up to subsequences,
\begin{align}\label{all embeddings}
\begin{split}
    & u_{n} \rightharpoonup u \text { in } X_{p}(\Omega) \\
& u_{n} \rightarrow u \text { in } L^{t}(\Omega) \text { for any } t \in[1, p_{s_{\sharp}}^{*}),  \\
& u_{n} \rightarrow u \text { a.e. in } \mathbb{R}^N ,
\end{split}
\end{align}
and all the limits appearing below exist (possibly after passing to a further subsequence). In particular, since $(u_n)$ is bounded and $\mathcal{E}'(u_n)\to0$, we have $\langle\mathcal{E}'(u_n),u_n\rangle\to0$. If $\mu^+(\{1\})>0$, then, by Lemma \ref{lem grad cgt}, up to a further subsequence,
\[
\nabla u_n\to\nabla u
\quad\text{a.e. in }\Omega.
\]
In this case, by the boundedness of $(\nabla u_n)$ in $L^p(\Omega;\mathbb R^N)$, we also obtain
\[
\mathcal A_p(\nabla u_n)
\rightharpoonup
\mathcal A_p(\nabla u)
\quad\text{in }L^{p'}(\Omega;\mathbb R^N),
\]
where $p'=p/(p-1)$. To deal with the strictly nonlocal contributions, we consider the measures
\[
d\nu^\pm(x,y,s):=
\frac{c_{N,s,p}}{|x-y|^{N+sp}}
\,dx\,dy\,d\mu^\pm(s)
\]
on $\mathbb{R}^{2N}\times(0,1)$. By the boundedness of $(u_n)$ in $X_p(\Omega)$ and Lemma \ref{reabsorb property}, the sequences
\[
\mathcal{A}_p(u_n(x)-u_n(y))
\]
are bounded in $L^{p'}(d\nu^\pm)$. Furthermore, by \eqref{all embeddings}, we have
\[
\mathcal{A}_p(u_n(x)-u_n(y))
\to
\mathcal{A}_p(u(x)-u(y))
\quad \nu^\pm\text{-a.e.}
\]
Consequently,
\[
\mathcal{A}_p(u_n(x)-u_n(y))
\rightharpoonup
\mathcal{A}_p(u(x)-u(y))
\quad\text{in }L^{p'}(d\nu^\pm).
\]
Since $v(x)-v(y)\in L^p(d\nu^\pm)$ for every $v\in X_p(\Omega)$, we obtain
\[
\int_{(0,1)}
\mathcal{B}_{s,p}(u_n,v)\,d\mu^\pm(s)
\to
\int_{(0,1)}
\mathcal{B}_{s,p}(u,v)\,d\mu^\pm(s).
\]
The contributions corresponding to $s=0$ converge by the strong convergence of $(u_n)$ in $L^p(\Omega)$. Combining the above convergence properties,
we deduce that
\[
\langle u_n,v\rangle_\pm
\to
\langle u,v\rangle_\pm
\quad\text{for every }v\in X_p(\Omega).
\]
Furthermore, by Proposition \ref{HS embedding lem} and \eqref{all embeddings},
we have
\[
|u_n|^{p_{s_\sharp,\alpha}^*-2}u_n
\rightharpoonup
|u|^{p_{s_\sharp,\alpha}^*-2}u
\]
weakly in
\[
L^{p_{s_\sharp,\alpha}^*/(p_{s_\sharp,\alpha}^*-1)}
(\Omega,|x|^{-\alpha}\,dx).
\]
Hence, using also the strong convergence in $L^p(\Omega)$, we obtain
\[
\langle\mathcal{E}'(u),v\rangle
=
\lim_{n\to\infty}
\langle\mathcal{E}'(u_n),v\rangle=0
\]
for every $v\in X_p(\Omega)$, that is, $u$ is a weak solution of \eqref{main pr 1}.

We set $\widetilde{u}_{n}:=u_{n}-u$. By \cite[Theorem 1]{BL-83} we have that
\begin{equation}\label{st conv tech1}
\int_{\Omega}\frac{\left|u\right|^{p_{s_{\sharp},\alpha}^{*}}}{|x|^\alpha} d x=\lim _{n \rightarrow+\infty}\left(\int_{\Omega}\frac{\left|u_{n}\right|^{p_{s_{\sharp},\alpha}^{*}}}{|x|^\alpha} d x-\int_{\Omega}\frac{\left|\widetilde{u}_{n}\right|^{p_{s_{\sharp},\alpha}^{*}}}{|x|^\alpha} d x\right) .
\end{equation}
Moreover, in view of \eqref{all embeddings} and the additional almost everywhere convergence of the gradients provided by Lemma \ref{lem grad cgt} whenever $\mu^+(\{1\})>0$, we can apply Lemma \ref{BL lemma} to obtain
\begin{equation}\label{st conv tech2}
\int_{[0,1]}[u]_{s, p}^{p} d \mu^{ \pm}(s)=\lim _{n \rightarrow+\infty} \left(\int_{[0,1]}\left[u_{n}\right]_{s, p}^{p} d \mu^{ \pm}(s)-\int_{[0,1]}\left[\widetilde{u}_{n}\right]_{s, p}^{p} d \mu^{ \pm}(s)\right).
\end{equation}
Since $u$ is a weak solution, testing Definition \ref{WS problem1} with $v:=u$ gives
\begin{equation}\label{st conv tech3}
\left[\rho_{p}(u)\right]^{p}-\int_{[0, \bar{s}]}[u]_{s, p}^{p} d \mu^{-}(s)- \int_{\Omega}\frac{\left|u\right|^{p_{s_{\sharp},\alpha}^{*}}}{|x|^\alpha} d x=\lambda \int_{\Omega} \left|u\right|^p d x. 
\end{equation}
Using $\langle\mathcal{E}'(u_n),u_n\rangle\to0$ and the strong convergence in $L^p(\Omega)$ from \eqref{all embeddings}, we get
\begin{equation}\label{st conv tech4}
\lim _{n \rightarrow+\infty}\left(\left[\rho_p\left(u_n\right)\right]^p-\int_{[0, \bar{s}]}\left[u_n\right]_{s, p}^p d \mu^{-}(s)-\int_{\Omega}\frac{\left|u_n\right|^{p_{s_{\sharp},\alpha}^{*}}}{|x|^\alpha} d x\right)=\lambda \int_{\Omega} \left|u\right|^p d x.
\end{equation}
Thus, from \eqref{st conv tech3} and \eqref{st conv tech4} we deduce that  
\begin{align*}
&\lim _{n \rightarrow+\infty}\left(\left[\rho_p\left(u_n\right)\right]^p-\int_{[0, \bar{s}]}\left[u_n\right]_{s, p}^p d \mu^{-}(s)-\int_{\Omega}\frac{\left|u_n\right|^{p_{s_{\sharp},\alpha}^{*}}}{|x|^\alpha} d x\right)\\
&\quad \quad \quad =\left[\rho_{p}(u)\right]^{p}-\int_{[0, \bar{s}]}[u]_{s, p}^{p} d \mu^{-}(s)- \int_{\Omega}\frac{\left|u\right|^{p_{s_{\sharp},\alpha}^{*}}}{|x|^\alpha} d x.
\end{align*}
Consequently, using \eqref{st conv tech1} and \eqref{st conv tech2} yields
\begin{equation}\label{st conv tech5}
    \lim _{n \rightarrow+\infty}\left(\left[\rho_p\left(\widetilde{u}_n\right)\right]^p-\int_{[0, \bar{s}]}\left[\widetilde{u}_n\right]_{s, p}^p d \mu^{-}(s)-\int_{\Omega}\frac{\left|\widetilde{u}_n\right|^{p_{s_{\sharp},\alpha}^{*}}}{|x|^\alpha} d x\right)=0.
\end{equation}
Recalling the definition of the Hardy-Sobolev constant in \eqref{HS constant}, which gives $\int_{\Omega}|\widetilde{u}_n|^{p_{s_{\sharp},\alpha}^{*}}|x|^{-\alpha} d x\leq\left(\mathcal{S}_\alpha(p)^{-1}\left[\rho_{p}\left(\widetilde{u}_{n}\right)\right]^{p}\right)^{p_{s_\sharp,\alpha}^{*} / p}$, we further obtain from \eqref{st conv tech5}
\begin{align*}
    &\lim _{n \rightarrow+\infty}\left[\left[\rho_{p}\left(\widetilde{u}_{n}\right)\right]^{p}-\int_{[0, \bar{s}]}\left[\widetilde{u}_{n}\right]_{s, p}^{p} d \mu^{-}(s)-\left(\frac{1}{\mathcal{S}_\alpha(p)} \int_{[0,1]}\left[\widetilde{u}_{n}\right]_{s, p}^{p} d \mu^{+}(s)\right)^{p_{s_\sharp,\alpha}^{*} / p}\right]\\
    &=\lim _{n \rightarrow+\infty}\left[\left[\rho_{p}\left(\widetilde{u}_{n}\right)\right]^{p}-\int_{[0, \bar{s}]}\left[\widetilde{u}_{n}\right]_{s, p}^{p} d \mu^{-}(s)-\frac{\left[\rho_{p}\left(\widetilde{u}_{n}\right)\right]^{p_{s_\sharp,\alpha}^{*}}}{(\mathcal{S}_\alpha(p))^{p_{s_\sharp,\alpha}^{*} / p}} \right] \leq 0.
\end{align*}
Applying again Lemma \ref{reabsorb property}, gives us
\begin{align}\label{st un fin}
    &\lim _{n \rightarrow+\infty}\left(\left(1-c_0 \gamma\right)\left[\rho_{p}\left(\widetilde{u}_{n}\right)\right]^{p}-\frac{\left[\rho_{p}\left(\widetilde{u}_{n}\right)\right]^{p_{s_\sharp,\alpha}^{*}}}{(\mathcal{S}_\alpha(p))^{p_{s_\sharp,\alpha}^{*} / p}}\right)\\
    &\quad \quad=\lim _{n \rightarrow+\infty}\frac{\left[\rho_{p}\left(\widetilde{u}_{n}\right)\right]^{p}}{(\mathcal{S}_\alpha(p))^{p_{s_\sharp,\alpha}^{*} / p}}\left[\left(1-c_0 \gamma\right)(\mathcal{S}_\alpha(p))^{p_{s_\sharp,\alpha}^{*} / p}-\left[\rho_{p}\left(\widetilde{u}_{n}\right)\right]^{p_{s_{\sharp},\alpha}^{*}-p}\right] \leq 0. \nonumber
\end{align}

Now we claim that
$$\lim_{n\to+\infty}\left(\left(1-c_0 \gamma\right)(\mathcal{S}_\alpha(p))^{p_{s_\sharp,\alpha}^{*} / p}-\left[\rho_{p}\left(\widetilde{u}_{n}\right)\right]^{p_{s_{\sharp},\alpha}^{*}-p}\right)>0.$$
To this end, we rewrite the energy level $c$ in \eqref{E tends c} in view of \eqref{st conv tech4} as:
\begin{align*}
c & =\lim _{n \rightarrow+\infty}\left[\left(\frac{1}{p}-\frac{1}{p_{s_\sharp,\alpha}^{*}}\right)\left(\left[\rho_{p}\left(u_{n}\right)\right]^{p}-\int_{[0, \bar{s}]}\left[u_{n}\right]_{s, p}^{p} d \mu^{-}(s)\right)-\frac{\lambda}{p} \int_{\Omega}\left|u_{n}\right|^{p} d x\right]\\
&+\frac{\lambda}{p_{s_\sharp,\alpha}^{*}} \int_{\Omega}|u|^{p} d x .
\end{align*}
Then, the strong convergence in \eqref{all embeddings} implies that
$$
c= \frac{ps_{\sharp}-\alpha}{p(N-\alpha)}\lim _{n \rightarrow+\infty}\left(\left[\rho_{p}\left(u_{n}\right)\right]^{p}-\int_{[0, \bar{s}]}\left[u_{n}\right]_{s, p}^{p} d \mu^{-}(s)\right)-\frac{\lambda (ps_{\sharp}-\alpha)}{p(N-\alpha)} \int_{\Omega}|u|^{p} d x ,
$$
or equivalently 
$$
\frac{cp(N-\alpha)}{ps_{\sharp}-\alpha}= \lim _{n \rightarrow+\infty}\left(\left[\rho_{p}\left(u_{n}\right)\right]^{p}-\int_{[0, \bar{s}]}\left[u_{n}\right]_{s, p}^{p} d \mu^{-}(s)\right)-\lambda \int_{\Omega}|u|^{p} d x.
$$
Consequently, using \eqref{st conv tech2} and \eqref{st conv tech3} and applying Lemma \ref{reabsorb property} to $\widetilde u_n$, we arrive at
\begin{align*}
    &\frac{cp(N-\alpha)}{ps_{\sharp}-\alpha}\\
    &=\lim _{n \rightarrow+\infty}\left(\left[\rho_{p}(u)\right]^{p}+\left[\rho_{p}\left(\widetilde{u}_{n}\right)\right]^{p}-\int_{[0, \bar{s}]}[u]_{s, p}^{p} d \mu^{-}(s)-\int_{[0, \bar{s}]}\left[\widetilde{u}_{n}\right]_{s, p}^{p} d \mu^{-}(s)\right)-\lambda \int_{\Omega}|u|^{p} d x\\
    &=\lim _{n \rightarrow+\infty}\left(\left[\rho_{p}\left(\widetilde{u}_{n}\right)\right]^{p}-\int_{[0, \bar{s}]}\left[\widetilde{u}_{n}\right]_{s, p}^{p} d \mu^{-}(s)\right)+\int_{\Omega}\frac{\left|u\right|^{p_{s_{\sharp},\alpha}^{*}}}{|x|^\alpha} d x\\
    &\geq \lim _{n \rightarrow+\infty}\left(1-c_0 \gamma\right)\left[\rho_{p}\left(\widetilde{u}_{n}\right)\right]^{p}.
\end{align*}
This, together with \eqref{bound for level 1}, implies that
$$
\left(\left(1-\theta_{0}\right) \mathcal{S}_\alpha(p)\right)^{(N-\alpha) / (p s_{\sharp}-\alpha) }=\frac{c^*p(N-\alpha)}{ps_{\sharp}-\alpha}>\frac{cp(N-\alpha)}{ps_{\sharp}-\alpha} \geq \lim _{n \rightarrow+\infty}\left(1-c_0 \gamma\right)\left[\rho_{p}\left(\widetilde{u}_{n}\right)\right]^{p}.
$$
Using this inequality we further obtain that
\begin{align*}
& \lim _{n \rightarrow+\infty}\left(\left(1-c_0\gamma\right)(\mathcal{S}_\alpha(p))^{p_{s_\sharp,\alpha}^{*} / p}-\left[\rho_{p}\left(\widetilde{u}_{n}\right)\right]^{p_{s_\sharp,\alpha}^{*}-p}\right) \\
& \quad=\left(1-c_0 \gamma\right)(\mathcal{S}_\alpha(p))^{(N-\alpha) /\left(N-ps_{\sharp} \right)}-\lim_{n \rightarrow+\infty}\left(\left[\rho_{p}\left(\widetilde{u}_{n}\right)\right]^{p}\right)^{ (ps_{\sharp}-\alpha) / (N-ps_{\sharp})} \\
& \quad > \left(1-c_0 \gamma\right)(\mathcal{S}_\alpha(p))^{(N-\alpha) /(N-p s_{\sharp} )}-\left(\frac{\left(\left(1-\theta_{0}\right) \mathcal{S}_\alpha(p)\right)^{(N-\alpha) / (ps_{\sharp}-\alpha)}}{1-c_0 \gamma}\right)^{(ps_{\sharp}-\alpha) /(N-ps_{\sharp})} \\
& \quad=\left[1-c_0 \gamma-\left(\frac{\left(1-\theta_{0}\right)^{(N-\alpha) / (ps_{\sharp}-\alpha)}}{1-c_0 \gamma}\right)^{(ps_{\sharp}-\alpha) /(N-ps_{\sharp})}\right](\mathcal{S}_\alpha(p))^{(N-\alpha) /(N-s_{\sharp} p)}.
\end{align*}
Observe that we have
$$
\lim _{\gamma \searrow 0} \left[1-c_0 \gamma-\left(\frac{\left(1-\theta_{0}\right)^{(N-\alpha) / (ps_{\sharp}-\alpha)}}{1-c_0 \gamma}\right)^{(ps_{\sharp}-\alpha) /(N-ps_{\sharp})}\right]=1-\left(1-\theta_{0}\right)^{(N-\alpha) /(N-ps_{\sharp} )}>0.
$$
Thus, there exists $\gamma_0>0$, depending only on $c_0$, $N$, $p$, $s_\sharp$, $\alpha$ and $\theta_0$, such that $c_0\gamma_0<1$ and the bracket above is nonnegative for all $\gamma\in[0,\gamma_0]$. For such $\gamma$ we conclude that
$$
\lim _{n \rightarrow+\infty}\left(\left(1-c_0\gamma\right)(\mathcal{S}_\alpha(p))^{p_{s_\sharp,\alpha}^{*} / p}-\left[\rho_{p}\left(\widetilde{u}_{n}\right)\right]^{p_{s_\sharp,\alpha}^{*}-p}\right) >0.
$$
Combining this with \eqref{st un fin} gives
$$
\lim _{n \rightarrow+\infty} \rho_{p}\left(\widetilde{u}_{n}\right)=0.
$$
Hence, $u_{n} \rightarrow u$ in $X_{p}(\Omega)$ as $n \rightarrow+\infty$.
\end{proof}

The next result confirms the validity of \ref{Word:F3}.
\begin{lem}\label{PS condition lem}
 Let $\theta_{0} \in(0,1)$ and let $c^*$ be defined by
\eqref{bound for level 1}.
Then, there exists $\gamma_{0}>0$, depending on $N, \Omega, p, s_{\sharp}, \alpha$ and $\theta_{0}$, such that if $\gamma \in\left[0, \gamma_{0}\right]$ and $c \in$ $\left(0, c^{*}\right)$, then the functional in \eqref{EL func 2} satisfies the $(PS)_c$ condition at level $c.$
\end{lem}

\begin{proof}
    We assume $c_0\gamma<1$ and keep the notation $\mathcal{A}_p(t)=|t|^{p-2}t$. Take $c \in\left(0, c^{*}\right)$ and let $\{u_{n}\} \subset X_{p}(\Omega)$ be a $(PS)_c$ sequence for $\mathcal{G}$, that is,
\begin{align}\label{level c}
\begin{split}
    \lim _{n \rightarrow+\infty} \mathcal{G}\left(u_{n}\right) & =\lim _{n \rightarrow+\infty} \Bigg[\frac{1}{p}\left[\rho_{p}\left(u_{n}\right)\right]^{p}-\frac{1}{p} \int_{[0, \bar{s}]}\left[u_{n}\right]_{s, p}^{p} d \mu^{-}(s)\\
    &-\frac{\lambda}{r} \int_{\Omega}\left|u_{n}\right|^{r} d x-\frac{1}{p_{s_{\sharp},\alpha}^{*}} \int_{\Omega}\frac{\left|u_{n}\right|^{p_{s_{\sharp},\alpha}^{*}}}{|x|^\alpha} d x \Bigg]=c
\end{split}
\end{align}
and
\begin{align}\label{derivative}
\lim_{n\to+\infty}
\sup_{\rho_p(v)\leq1}
\left|\langle\mathcal G'(u_n),v\rangle\right|
&=\lim_{n\to+\infty}
\sup_{\rho_p(v)\leq1}
\Bigg|
\int_{[0,1]}\mathcal B_{s,p}(u_n,v)\,d\mu^+(s)
\nonumber\\
&\qquad
-\int_{[0,\bar{s}]}
\mathcal B_{s,p}(u_n,v)\,d\mu^-(s)
\\
&\qquad
-\lambda\int_\Omega |u_n|^{r-2}u_nv\,dx
-\int_\Omega
\frac{|u_n|^{p_{s_\sharp,\alpha}^*-2}u_nv}
{|x|^\alpha}\,dx
\Bigg|=0.
\nonumber
\end{align}
If we put $v:=u_{n}$ in the expression of $\langle \mathcal{G}^{\prime}\left(u_{n}\right), v\rangle$, we obtain
\begin{align*}
\langle \mathcal{G}^{\prime}\left(u_{n}\right), u_n\rangle & = \left[\rho_{p}\left(u_{n}\right)\right]^{p}-\int_{[0, \bar{s}]}\left[u_{n}\right]_{s, p}^{p} d \mu^{-}(s)  -\lambda \int_{\Omega}\left|u_{n}\right|^{r} d x-\int_{\Omega}\frac{\left|u_{n}\right|^{p_{s_{\sharp},\alpha}^{*}}}{|x|^\alpha} d x \\
& =  p \mathcal{G}\left(u_{n}\right)+\lambda\left(\frac{p}{r}-1\right) \int_{\Omega}\left|u_{n}\right|^{r} d x + \left( \frac{p}{p_{s_\sharp,\alpha}^{*}}-1\right)\int_{\Omega}\frac{\left|u_{n}\right|^{p_{s_{\sharp},\alpha}^{*}}}{|x|^\alpha} d x .
\end{align*}
Consequently, by \eqref{level c} and \eqref{derivative}, we obtain for large $n$ that
\begin{equation}\label{G bound}
\lambda\left(\frac{1}{p}-\frac{1}{r}\right) \int_{\Omega}\left|u_{n}\right|^{r} d x + \left( \frac{1}{p}-\frac{1}{p_{s_\sharp,\alpha}^{*}}\right)\int_{\Omega}\frac{\left|u_{n}\right|^{p_{s_{\sharp},\alpha}^{*}}}{|x|^\alpha} d x \leq c+1+\frac{1}{p}\rho_p(u_n),
\end{equation}
where both coefficients on the left-hand side are positive, since $p<r<p_{s_\sharp,\alpha}^{*}$.
Furthermore, by Lemma \ref{reabsorb property}, we have
\begin{equation*}
    \int_{[0, \bar{s}]}\left[u_{n}\right]_{s, p}^{p} d \mu^{-}(s) \leq c_{0} \gamma \int_{[\bar{s}, 1]}\left[u_{n}\right]_{s, p}^{p} d \mu^{+}(s) \leq c_{0} \gamma\left[\rho_{p}\left(u_{n}\right)\right]^{p},
\end{equation*}
with $c_0=c_0(N, \Omega, p)$ as in Lemma \ref{reabsorb property}.
Therefore,
\begin{equation}\label{main ineq in proof}
\left[\rho_{p}\left(u_{n}\right)\right]^{p}-\int_{[0, \bar{s}]}\left[u_{n}\right]_{s, p}^{p} d \mu^{-}(s) \geq\left(1-c_0 \gamma\right)\left[\rho_{p}\left(u_{n}\right)\right]^{p}.
\end{equation}
From this, \eqref{level c} and \eqref{G bound}, we obtain $\frac{1-c_0\gamma}{p}\left[\rho_{p}\left(u_{n}\right)\right]^{p}\leq C(1+\rho_p(u_n))$ for large $n$, with $C$ independent of $n$, so that $\rho_{p}\left(u_{n}\right)$ is bounded uniformly in $n$, since $1-c_0 \gamma>0$. Consequently, by Lemma \ref{uniform prop} and Proposition \ref{embedding lem}, there exists $u \in X_{p}(\Omega)$ such that, up to a subsequence,
\begin{align}\label{convergences}
\begin{split}
    & u_{n} \rightharpoonup u \text { in } X_{p}(\Omega) \\
& u_{n} \rightarrow u \text { in } L^{t}(\Omega) \text { for any } t \in [1, p_{s_{\sharp}}^{*}),  \\
& u_{n} \rightarrow u \text { a.e. in } \mathbb{R}^N.
\end{split}
\end{align}
If $\mu^+(\{1\})>0$, then, by Lemma \ref{lem grad cgt}, up to a further subsequence,
\[
\nabla u_n\to\nabla u
\quad\text{a.e. in }\Omega.
\]
Consequently, all the hypotheses of Lemma \ref{BL lemma} are satisfied. Note that $r<p_{s_\sharp,\alpha}^*\leq p_{s_\sharp}^*$, so that $u_n\to u$ strongly in $L^r(\Omega)$. Hence, arguing as in the proof of Lemma
\ref{PS condition lem1}, we obtain
\[
\langle\mathcal{G}'(u),v\rangle
=
\lim_{n\to\infty}
\langle\mathcal{G}'(u_n),v\rangle=0
\]
for every $v\in X_p(\Omega)$. Thus, $u$ is a weak solution of \eqref{main pr 2}. Moreover, by the boundedness of $(u_n)$ and the fact that $\mathcal{G}'(u_n)\to0$, we have
\[
\langle\mathcal{G}'(u_n),u_n\rangle\to0.
\]
It remains to show that $u_n\to u$ in $X_p(\Omega)$ as $n\to+\infty$. Now, defining $\widetilde{u}_n:=u_n-u$, applying Lemma \ref{BL lemma}, and arguing
as in \eqref{st conv tech3}, \eqref{st conv tech4} and \eqref{st un fin},
we obtain
\begin{equation}\label{v=u}
\left[\rho_{p}(u)\right]^{p}-\int_{[0, \bar{s}]}[u]_{s, p}^{p} d \mu^{-}(s)-\int_{\Omega}\frac{\left|u\right|^{p_{s_{\sharp},\alpha}^{*}}}{|x|^\alpha} d x=\lambda\int_{\Omega}|u|^{r} d x,
\end{equation}
\begin{equation}\label{ex eq 2}
\lim _{n \rightarrow+\infty} \left(\left[\rho_{p}(u_n)\right]^{p}-\int_{[0, \bar{s}]}[u_n]_{s, p}^{p} d \mu^{-}(s)-\int_{\Omega}\frac{\left|u_{n}\right|^{p_{s_{\sharp},\alpha}^{*}}}{|x|^\alpha} d x\right)=\lambda\int_{\Omega}|u|^{r} d x,
\end{equation}
and
\begin{equation}\label{main ineq 2}
\lim _{n \rightarrow+\infty}\left[\rho_{p}\left(\widetilde{u}_{n}\right)\right]^{p}\left[\left(1-c_0 \gamma\right)(\mathcal{S}_{\alpha}(p))^{p_{s_\sharp,\alpha}^{*} / p}-\left[\rho_{p}\left(\widetilde{u}_{n}\right)\right]^{p_{s_\sharp,\alpha}^{*}-p}\right] \leq 0 .
\end{equation}
Hence, in order to complete the proof, it suffices to show that
$$\lim_{n\to+\infty}\left(\left(1-c_0 \gamma\right)(\mathcal{S}_{\alpha}(p))^{p_{s_\sharp,\alpha}^{*} / p}-\left[\rho_{p}\left(\widetilde{u}_{n}\right)\right]^{p_{s_\sharp,\alpha}^{*}-p}\right)> 0.$$
Applying \eqref{ex eq 2}, we obtain from \eqref{level c} that
\begin{align*}
c & =\lim _{n \rightarrow+\infty} \Bigg[\frac{1}{p}\left[\rho_{p}\left(u_{n}\right)\right]^{p}-\frac{1}{p} \int_{[0, \bar{s}]}\left[u_{n}\right]_{s, p}^{p} d \mu^{-}(s)-\frac{\lambda}{r} \int_{\Omega}\left|u_{n}\right|^{r} d x-\frac{1}{p_{s_{\sharp},\alpha}^{*}} \int_{\Omega}\frac{\left|u_{n}\right|^{p_{s_{\sharp},\alpha}^{*}}}{|x|^\alpha} d x \Bigg]\\
& =\lim _{n \rightarrow+\infty}\Bigg[\left(\frac{1}{p}-\frac{1}{p_{s_{\sharp},\alpha}^{*}}\right)\left(\left[\rho_{p}\left(u_{n}\right)\right]^{p}-\int_{[0, \bar{s}]}\left[u_{n}\right]_{s, p}^{p} d \mu^{-}(s)\right)-\frac{\lambda}{r} \int_{\Omega}\left|u_{n}\right|^{r} d x\Bigg]\\
&+\frac{\lambda}{p_{s_{\sharp},\alpha}^{*}} \int_{\Omega}|u|^{r} d x .
\end{align*}
This and \eqref{convergences} yield that
\begin{equation*}
    c=\frac{ps_{\sharp}-\alpha}{p(N-\alpha)}\lim _{n \rightarrow+\infty}\left(\left[\rho_{p}\left(u_{n}\right)\right]^{p}-\int_{[0, \bar{s}]}\left[u_{n}\right]_{s, p}^{p} d \mu^{-}(s)\right)-\lambda\left(\frac{1}{r}-\frac{1}{p_{s_{\sharp},\alpha}^{*}}\right) \int_{\Omega}|u|^{r} d x .
\end{equation*}
Consequently, by invoking Lemma \ref{BL lemma} and \eqref{v=u}, we conclude that
\begin{align*}
\frac{cp(N-\alpha)}{ps_{\sharp}-\alpha}&=\lim _{n \rightarrow+\infty}\left(\left[\rho_{p}(u)\right]^{p}+\left[\rho_{p}\left(\widetilde{u}_{n}\right)\right]^{p}-\int_{[0, \bar{s}]}[u]_{s, p}^{p} d \mu^{-}(s)-\int_{[0, \bar{s}]}\left[\widetilde{u}_{n}\right]_{s, p}^{p} d \mu^{-}(s)\right)\\
&-\lambda \frac{p(N-\alpha)}{ps_{\sharp}-\alpha}\left(\frac{1}{r}-\frac{1}{p_{s_{\sharp},\alpha}^{*}}\right) \int_{\Omega}|u|^{r} d x\\
&=\lim _{n \rightarrow+\infty}\left(\left[\rho_{p}\left(\widetilde{u}_{n}\right)\right]^{p}-\int_{[0, \bar{s}]}\left[\widetilde{u}_{n}\right]_{s, p}^{p} d \mu^{-}(s)\right)+\int_{\Omega}\frac{\left|u\right|^{p_{s_{\sharp},\alpha}^{*}}}{|x|^\alpha} d x\\
    &+\lambda\left(1- \frac{p(N-\alpha)}{ps_{\sharp}-\alpha}\left(\frac{1}{r}-\frac{1}{p_{s_{\sharp},\alpha}^{*}}\right)\right) \int_{\Omega}|u|^{r} d x.
\end{align*}
Since $1- \frac{p(N-\alpha)}{ps_{\sharp}-\alpha}\left(\frac{1}{r}-\frac{1}{p_{s_{\sharp},\alpha}^{*}}\right)=\frac{(N-\alpha)(r-p)}{r(ps_\sharp-\alpha)}>0$, applying \eqref{main ineq in proof} again for $\widetilde{u}_{n}$ instead of $u_{n}$, we get
\begin{align*}
\frac{cp(N-\alpha)}{ps_{\sharp}-\alpha}& \geq \lim _{n \rightarrow+\infty}\left(1-c_0 \gamma\right)\left[\rho_{p}\left(\widetilde{u}_{n}\right)\right]^{p}+\int_{\Omega}\frac{\left|u\right|^{p_{s_{\sharp},\alpha}^{*}}}{|x|^\alpha} d x\\
&+\lambda\left(1- \frac{p(N-\alpha)}{ps_{\sharp}-\alpha}\left(\frac{1}{r}-\frac{1}{p_{s_{\sharp},\alpha}^{*}}\right)\right) \int_{\Omega}|u|^{r} d x \\
& \geq \lim _{n \rightarrow+\infty}\left(1-c_0 \gamma\right)\left[\rho_{p}\left(\widetilde{u}_{n}\right)\right]^{p} .
\end{align*}
From this, the rest of the proof follows exactly as in Lemma \ref{PS condition lem1}, with the same $\gamma_0$. Thus, the proof is complete.
\end{proof}

\section{Proofs of Main Results}

\begin{proof}[Proof of Theorem \ref{main result 1}]
     In Section 4 we have verified that, under the hypotheses of Theorem \ref{main result 1}, all the abstract conditions stated in Section 3 are satisfied, with $\eta=c_0\gamma$ as in \eqref{eta gamma}, provided that $\gamma$ is small.

     We may therefore apply Theorem \ref{main abst thm 2} with
$\beta$ and $c^*$ chosen as in \eqref{tech F1 2} and \eqref{bound for level 1}, which in turn yields the conclusion of Theorem \ref{main result 1} as a special case.

In order for this argument to work, we must ensure that the parameter $\theta_0\in(0,1)$ appearing in \eqref{bound for level 1} can be chosen so as to satisfy \eqref{abst thm 2 cond}. To this end, we observe that \eqref{abst thm 2 cond} in this specific case boils down to
$$
\lambda_{l}-\left(\frac{1}{V_\alpha(\Omega)^{(p s_\sharp-\alpha)/(N-p s_\sharp)}}\right)^{p / p_{s_\sharp,\alpha}^{*}}\left(\frac{p p_{s_\sharp,\alpha}^{*} c^{*}}{p_{s_\sharp,\alpha}^{*}-p}\right)^{1-p / p_{s_\sharp,\alpha}^{*}}<\lambda<\lambda_{l},
$$
that is
$$
\lambda_{l}-\left(\frac{p(N-\alpha) c^{*}}{V_\alpha(\Omega) (ps_{\sharp}-\alpha)}\right)^{(ps_{\sharp}-\alpha) /(N-\alpha)}<\lambda<\lambda_{l},
$$
which in turn, recalling \eqref{bound for level 1}, reduces to
$$
\lambda_{l}-\frac{\left(1-\theta_{0}\right) \mathcal{S}_\alpha(p)}{V_\alpha(\Omega)^{(ps_{\sharp}-\alpha) /(N-\alpha)}}<\lambda<\lambda_{l}.
$$

The condition is guaranteed by the structural assumption in \eqref{main res 1 cond}, which enables us to define
$$
\theta_{0}:=\frac{1}{2}\left(1-\frac{V_\alpha(\Omega)^{(ps_{\sharp}-\alpha) /(N-\alpha)}}{\mathcal{S}_\alpha(p)}\left(\lambda_{l}-\lambda\right)\right) \in\left(0,\tfrac12\right) .
$$
Indeed, setting $a:=V_\alpha(\Omega)^{(ps_{\sharp}-\alpha) /(N-\alpha)}(\lambda_l-\lambda)/\mathcal{S}_\alpha(p)$, assumption \eqref{main res 1 cond} gives $a\in(0,1)$, and $1-\theta_0=(1+a)/2>a$, which is exactly the required inequality.

With this choice of $\theta_0$ (which depends only on $N,\Omega,p,s_\sharp,\alpha,\mu,\lambda$ and $l$), let $\gamma_0'$ be given by Lemma \ref{PS condition lem1} and $\eta_0$ by Theorem \ref{main abst thm 2}, and set $\gamma_0:=\min\{\gamma_0',\eta_0/c_0\}$. Then, for $\gamma\in[0,\gamma_0]$, both \ref{Word:F3prime} and the condition $\eta=c_0\gamma\in[0,\eta_0]$ hold, and Theorem \ref{main abst thm 2} yields $m$ distinct pairs of nontrivial solutions. Hence, the proof is complete.
\end{proof}

\begin{proof}[Proof of Theorem \ref{main result 2}]
In Section 4 we have verified that, under the hypotheses of Theorem \ref{main result 2}, all the abstract conditions stated in Section 3 are satisfied, provided that $\gamma$ is small. Hence, we can apply Theorem \ref{main abst thm 1} with
$\sigma$, $\beta$ and $c^*$ chosen as in \eqref{tech F1 3}, \eqref{tech F1 2} and \eqref{bound for level 1}, which in turn yields the conclusion of Theorem \ref{main result 2} as a particular case.

To make this argument work, we have to check that one can choose $\theta_{0} \in(0,1)$ in \eqref{bound for level 1} to satisfy \eqref{CPT abs as 1}. To this end, we observe that \eqref{CPT abs as 1} in this specific case boils down to
$$
\lambda>r|\Omega|^{r / p-1} \sup _{\tau>0}\left[\frac{\lambda_m}{p \tau^{r-p}}-\frac{c^*}{\tau^r}-\frac{ \tau^{p_{s_\sharp, \alpha}^*-r}}{p_{s_\sharp, \alpha}^* V_\alpha(\Omega)^{(p s_\sharp-\alpha)/(N-p s_\sharp)}}\right],
$$
which in turn, recalling \eqref{bound for level 1}, reduces to
\begin{align}\label{thm 2 pr t1}
    \lambda&>r|\Omega|^{r / p-1} \sup _{\tau>0}\Bigg[\frac{\lambda_m}{p \tau^{r-p}}-\frac{\left(p s_{\sharp}-\alpha\right)}{p(N-\alpha) \tau^r}((1-\theta_0)\mathcal{S}_\alpha(p))^{(N-\alpha) /\left(p s_{\sharp}-\alpha\right)}\\
    &-\frac{ \tau^{p_{s_\sharp, \alpha}^*-r}}{p_{s_\sharp, \alpha}^*  V_\alpha(\Omega)^{(p s_\sharp-\alpha)/(N-p s_\sharp)}}\Bigg].\nonumber
\end{align}
Define, for $\tau>0$,
\begin{equation*}
    A(\tau):=\frac{\lambda_m}{p \tau^{r-p}}-\frac{1}{\tau^r} \frac{p s_{\sharp}-\alpha}{p(N-\alpha)}(\mathcal{S}_\alpha(p))^{(N-\alpha) /\left(p s_{\sharp}-\alpha\right)}-\frac{\tau^{p_{s_\sharp, \alpha}^*-r}}{p_{s_{\sharp}, \alpha}^* V_\alpha(\Omega)^{\left(p s_{\sharp}-\alpha\right) /\left(N-ps_{\sharp} \right)}} .
\end{equation*}
Then \eqref{main thm 2 cond} is exactly
\begin{equation}\label{Atau 0}
    \lambda>r|\Omega|^{r / p-1} \sup _{\tau>0} A(\tau) .
\end{equation}

Now define the $\theta_0$-dependent version
\begin{equation*}
    A_{\theta_0}(\tau):=\frac{\lambda_m}{p \tau^{r-p}}-\frac{1}{\tau^r} \frac{p s_{\sharp}-\alpha}{p(N-\alpha)}\left(\left(1-\theta_0\right) \mathcal{S}_\alpha(p)\right)^{(N-\alpha) /\left(p s_{\sharp}-\alpha\right)}-\frac{\tau^{p_{s_\sharp, \alpha}^*-r}}{p_{s_{\sharp}, \alpha}^* V_\alpha(\Omega)^{\left(p s_{\sharp}-\alpha\right) /\left(N-ps_{\sharp} \right)}}  .
\end{equation*}
Then \eqref{thm 2 pr t1} is
\begin{equation*}
    \lambda>r|\Omega|^{r / p-1} \sup _{\tau>0} A_{\theta_0}(\tau) .
\end{equation*}

Since the inequality \eqref{Atau 0} is strict, we can assume that there exists $\varepsilon>0$ such that 
\begin{equation}\label{Atau 0.1}
     \lambda>r|\Omega|^{r / p-1} \left(\sup _{\tau>0} A(\tau)+\varepsilon\right) .
\end{equation}

Now set $\kappa:=\frac{p s_{\sharp}-\alpha}{p(N-\alpha)}(\mathcal{S}_\alpha(p))^{(N-\alpha) /\left(p s_{\sharp}-\alpha\right)}$ and $e:=(N-\alpha) /(p s_{\sharp}-\alpha)$. Then, for every $\tau>0$ and $\theta_0\in(0,1)$,
\begin{equation}\label{A diff}
    A(\tau)\leq A_{\theta_0}(\tau)=A(\tau)+\frac{\kappa\left(1-(1-\theta_0)^{e}\right)}{\tau^r},
\end{equation}
and $\theta_0\mapsto A_{\theta_0}(\tau)$ is nondecreasing. Since $A_{1/2}(\tau) \rightarrow-\infty$ as $\tau \rightarrow 0^{+}$ and as $\tau \rightarrow +\infty$, and $\sup_{\tau>0}A(\tau)$ is finite, there exist $0<\tau_{-}<\tau_{+}<\infty$ such that $A_{1/2}(\tau)<\sup_{\tau>0}A(\tau)$ for all $\tau\notin[\tau_-,\tau_+]$. Hence, for every $\theta_0\in(0,1/2]$, we have $A_{\theta_0}(\tau)\leq A_{1/2}(\tau)<\sup_{\tau>0}A(\tau)$ outside $[\tau_-,\tau_+]$, while \eqref{A diff} gives
$$
A_{\theta_0}(\tau)\leq \sup _{\tau>0} A(\tau)+\frac{\kappa\left(1-(1-\theta_0)^{e}\right)}{\tau_-^r}\quad\text{for }\tau\in[\tau_-,\tau_+].
$$
Consequently, choosing $\theta_0\in(0,1/2]$ so small that $\kappa\left(1-(1-\theta_0)^{e}\right)\tau_-^{-r}\leq\varepsilon$, we get
\begin{equation*}
    \sup _{\tau>0} A_{\theta_0}(\tau)\leq \sup _{\tau>0} A(\tau)+\varepsilon.
\end{equation*}
Combining this with \eqref{Atau 0.1} we obtain
\begin{equation*}
     \lambda>r|\Omega|^{r / p-1} \left(\sup _{\tau>0} A(\tau)+\varepsilon\right) \geq r|\Omega|^{r / p-1} \sup _{\tau>0} A_{\theta_0}(\tau),
\end{equation*}
that is, \eqref{thm 2 pr t1} holds. Note that $\theta_0$ depends only on $N,\Omega,p,s_\sharp,\alpha,r,\mu,\lambda$ and $m$.

Finally, let $\gamma_0>0$ be given by Lemma \ref{PS condition lem} for this $\theta_0$ (recall that $c_0\gamma_0<1$, so that \ref{Word:N1} holds with $\eta=c_0\gamma<1$). Then, for every $\gamma\in[0,\gamma_0]$, Theorem \ref{main abst thm 1} applies and yields $m$ distinct pairs of nontrivial solutions of the problem \eqref{main pr 2}. 

To prove the last assertion, fix $\theta_0=1/2$
and let $\widetilde{\gamma}_0>0$ be given by
Lemma~\ref{PS condition lem} corresponding to
this choice of $\theta_0$, with
$c_0\widetilde{\gamma}_0<1$.
Observe that $\widetilde{\gamma}_0$ is independent
of $m$ and $\lambda$. Since the right-hand side
of \eqref{thm 2 pr t1} is finite for every $m\geq1$,
there exists $\Lambda_m>0$ such that, for every
$\lambda>\Lambda_m$ and
$\gamma\in[0,\widetilde{\gamma}_0]$,
Theorem~\ref{main abst thm 1} yields at least
$m$ distinct pairs of nontrivial solutions
of the problem \eqref{main pr 2}. This completes the proof.
\end{proof}

\textbf{Conflict of interest statement}: On behalf of all authors, the corresponding author states that there is no conflict of interest.

\textbf{Data availability statement}: Data sharing is not applicable to this article as no datasets were generated or analysed during the current study.

\section*{Acknowledgement}
 YA is supported by the Bolashak Government Scholarship of the Republic of Kazakhstan. SG is supported by the ARG-MATRICS grant (No.~ANRF/ARGM/2025/001570/MTR) from ANRF, India. YA and MR are supported by the Methusalem program of the Ghent University Special Research Fund (BOF) (Grant number 01M01021). MR is also supported by UKRI EPSRC grant (Grant number UKRI3645) and the FWO Senior Research Grant G011522N. This work was completed while SG and VK  were visiting the Ghent Analysis \& PDE Center at Ghent University, Belgium. Both SG and VK gratefully acknowledge the financial support and excellent research facilities provided by the center.

\end{document}